\documentclass[11pt,letterpaper]{article}
\usepackage[letterpaper,textwidth=6.36in,textheight=8.91in,top=1.04in,
 headheight=15pt,headsep=16pt,footskip=28pt]{geometry}
\usepackage[T1]{fontenc}
\usepackage[sc]{mathpazo}
\usepackage{amsmath,amssymb,amsthm,mathtools,microtype,booktabs,enumitem}
\usepackage{xcolor,fancyhdr}
\definecolor{ink}{HTML}{123C52}
\definecolor{teal}{HTML}{006862}
\definecolor{ash}{HTML}{4B5B66}
\usepackage[unicode,colorlinks=true,linkcolor=teal,citecolor=teal,urlcolor=teal,
 pdftitle={Positive sectional curvature on the product of the four-sphere and complex projective three-space},
 pdfauthor={Kefeng Liu, Siyi Wang, Hao Xu},
 pdfsubject={Riemannian submersions onto both factors and two types of maximal fibers}]{hyperref}
\newtheorem{theorem}{Theorem}[section]
\newtheorem{lemma}[theorem]{Lemma}
\newtheorem{proposition}[theorem]{Proposition}
\newtheorem{corollary}[theorem]{Corollary}
\theoremstyle{definition}
\newtheorem{remark}[theorem]{Remark}
\numberwithin{equation}{section}
\setlist{topsep=4pt,itemsep=3pt,parsep=0pt,leftmargin=1.65em}
\allowdisplaybreaks[1]
\begin{document}
\thispagestyle{plain}
\begin{center}
{\huge Positive sectional curvature on
\(S^4\times\mathbb{CP}^3\)\par}
\vspace{9pt}
{\large Kefeng Liu\qquad Siyi Wang\qquad Hao Xu\par}
\end{center}
\vspace{4pt}
\begin{abstract}
We construct a real analytic metric of strictly positive sectional
curvature on \(S^4\times\mathbb{CP}^3\) for which both coordinate
projections are Riemannian submersions. The twistor map from the
second factor to a four-sphere is also a Riemannian submersion.
The same total space thus fibers over four-spheres with fibers
\(\mathbb{CP}^3\) and \(S^4\times S^2\).
To our knowledge, this is the first construction of positive sectional curvature on a product of two simply
connected compact rank-one symmetric spaces of different types.
\end{abstract}

\section{Introduction}

The round metric on \(S^4\) and the Fubini--Study metric on
\(\mathbb{CP}^3\) both have strictly positive sectional curvature.
Their product has a zero-curvature plane through every point.
Indeed, for a product metric the curvature numerator of a plane
spanned by \((u_1,u_2)\) and \((v_1,v_2)\) is
\[
  \langle R_1(u_1,v_1)v_1,u_1\rangle+
  \langle R_2(u_2,v_2)v_2,u_2\rangle .
\]
It vanishes whenever the plane is spanned by one direction from
each factor. We prove that a suitable coupling of the two factors
makes the sectional curvature positive on every real two-plane.

\begin{theorem}\label{main}
The standard smooth product \(S^4\times\mathbb{CP}^3\) admits a
real analytic Riemannian metric \(g\) of strictly positive
sectional curvature for which both coordinate projections
\[
\begin{aligned}
 \pi_1:(S^4\times\mathbb{CP}^3,g)&\longrightarrow (S^4,b_r),
          & (p,[q])&\longmapsto p,\\
 \pi_2:(S^4\times\mathbb{CP}^3,g)&\longrightarrow (\mathbb{CP}^3,c_r),
          & (p,[q])&\longmapsto [q]
\end{aligned}
\]
are Riemannian submersions. The twistor fibration
\(\nu:(\mathbb{CP}^3,c_r)\to(S^4,\bar b_r)\) is a Riemannian
submersion as well. The metrics \(61b_r\) and \(64\bar b_r\)
can be taken arbitrarily close to the unit round metric in
the \(C^\infty\) topology.
\end{theorem}

The metric is given by its inverse in \eqref{finalmetric}.
The three base metrics are specified in \eqref{basecometric}
and \eqref{twistorbase}. For
a fixed sufficiently small first parameter \(\delta>0\), the two
remaining parameters \(r,\lambda\) can be any sufficiently small
positive numbers. We obtain the quantitative estimate
\begin{equation}\label{minimumorder}
  c_\delta\lambda^2r^4\ \le\ \min\sec_g\
                \le\ C_\delta\lambda^2r^4
\end{equation}
with \(0<c_\delta\le C_\delta<\infty\). The minimum is over all
points and all two-planes. Section~\ref{application} explains the
consequence for a smooth homotopy four-sphere in place of \(S^4\).

\begin{corollary}\label{optimal}
The same positively curved metric admits two Riemannian
submersions onto four-spheres, with fibers
\[
                \mathbb{CP}^3\qquad\text{and}\qquad S^4\times S^2.
\]
Six is the largest possible fiber dimension of a smooth
surjective submersion from \(S^4\times\mathbb{CP}^3\) onto a
connected positive-dimensional manifold without boundary.
\end{corollary}

\begin{proof}
Take \(\pi_1\) and \(\nu\circ\pi_2\). The composition is a
Riemannian submersion because the two pullbacks of covectors
are isometric. Its fiber is \(S^4\) times a twistor fiber \(S^2\).
The two displayed fibers have different integral cohomology
rings, as the generator in degree two has nonzero square on the
first and zero square on the second.

For the upper bound put \(M_0=S^4\times\mathbb{CP}^3\). Any
such submersion lifts to the universal cover of the base because
\(M_0\) is simply connected. The lift is open and has compact
image, hence is onto. We may therefore take the base \(B_0\)
compact and simply connected. A proper submersion is a smooth
fiber bundle by Ehresmann's theorem. For its fiber \(F\),
\(8=\chi(M_0)=\chi(F)\chi(B_0)\), excluding odd-dimensional bases.

Orient the vertical bundle \(V_\pi=\ker d\pi\) of the lifted
map \(\pi\) by the orientations of total space and base.
For \(u\) the top integral cohomology class of \(B_0\) of
integral one, a regular fiber is Poincar\'e dual to \(\pi^*u\).
Consequently
\begin{equation}\label{transfer}
  \langle \pi^*u\smile e(V_\pi),[M_0]\rangle
  =\langle e(TF),[F]\rangle=\chi(F)\ne0 .
\end{equation}
If the base had dimension two, \(\pi^*u\) would be a nonzero
element of \(H^2(M_0;\mathbb Z)\) with square zero. This is
impossible since the hyperplane class from \(\mathbb{CP}^3\)
generates this group and its square has infinite order.
The base has dimension at least four.
\end{proof}

\subsection{The product problem and its history}\label{history}

\paragraph{Hopf's question.}
The classical case is \(S^2\times S^2\). According to Berger
\cite[p.~94]{Ber98}, Hopf was asking in the 1930s whether this
manifold could carry a metric of positive sectional curvature.
Chern placed the question first among the problems in his 1970
ICM address \cite[pp.~44--45]{Chern}. The expectation of a negative
answer appears in Bourguignon, Deschamps and Sentenac
\cite[\S1.0]{BDS72} and in Wilking's survey
\cite[Conjecture~5.4]{Wilking}. For the broader setting of
existence problems in differential geometry see Yau \cite{Yau}.
One can ask the same question about any product of two closed
manifolds of positive dimension. In the present example both
factors are compact rank-one symmetric spaces, of different
dimensions and with different cohomology rings.

A second question of Hopf concerns the sign of the Euler
characteristic in even dimensions. These questions are logically
distinct. In our case
\(\chi(S^4\times\mathbb{CP}^3)=2\cdot4=8\), so positivity of the
Euler characteristic gives no obstruction. The distinction is
especially clear for a product of two odd-dimensional spheres,
which has even dimension and Euler characteristic zero.

\paragraph{Why fixed mixed planes are insufficient.}
Berger's first-variation obstruction \cite{Ber66} has an elementary
explanation for the initial product used here. Every mixed plane
is tangent to the product of two closed geodesics, a totally
geodesic flat torus. For the projective factor the geodesic is the
image of a horizontal great circle under the Hopf map. In affine
coordinates \(s,t'\) on this torus, a metric variation \(k\)
changes the curvature numerator to first order by
\[
   \partial_s\partial_{t'}k_{12}
   -\tfrac12\big(\partial_s^2 k_{22}+\partial_{t'}^2 k_{11}\big).
\]
Its integral over the torus vanishes by periodicity. To deform into
positive curvature for positive parameter, this derivative would
have to be nonnegative everywhere. Hence it must vanish everywhere.
Strake \cite{Strake} studied such restrictions on curvature-increasing
variations.

Bourguignon, Deschamps and Sentenac established rigidity results for
analytic deformations of products without Killing fields
\cite[Theorem~7.8]{BDS72}. Their subsequent work
\cite[Theorem~4.1 and \S\S5.5--5.7]{BDS73} also illustrates a
difficulty at higher order. Positivity on each fixed mixed plane
can hold on an interval that depends on the plane. Nearby planes
can lose curvature as the parameter varies. Already the expression
\[
                z^2-4uz+u^2=(z-2u)^2-3u^2
\]
is positive at every fixed \(z\) for all sufficiently small \(u>0\)
depending on \(z\), but negative along \(z=2u\). We therefore
minimize over variations of both the point and the plane.

\paragraph{Deforming a metric with fewer zero planes.}
O'Neill's formula \cite{ON} describes how a Riemannian submersion
changes horizontal sectional curvature. Cheeger's deformation
\cite{Cheeger} applies it to the quotient of a Riemannian manifold
times a compact Lie group. M\"uter \cite{Mueter} analyzed how this
operation changes the zero-curvature planes. For the diagonal
action on \(S^2\times S^2\) it leaves a particularly simple family
of flats associated with common great circles.

Brendle and Hung \cite{BH} announced a positive answer to Hopf's
product question. Their construction starts from this diagonal
deformation and uses a third-order perturbation of the resulting
metric. Fang and Wu \cite{FW} gave a short and elegant proof by second-variation
argument. Burago and Qiu \cite{BQ} obtain positively curved metrics
converging smoothly to the round product. They also prove local
rigidity for a product of two metrics on \(S^2\) when neither
admits a nonzero Killing field.  Cavenaghi, Georgiev and Speran\c{c}a \cite{CGS} and
Li and Petersen \cite{LP22} constructed positively curved metrics
for which a coordinate projection is a Riemannian submersion.
These constructions use the geometry of the remaining flats to
determine which perturbations can increase curvature.

\paragraph{Positive sectional curvature on products.}
Guo, Fang and Lu \cite{GFL23} constructed a positively curved
metric on \(S^2\times S^3\) using a circle bundle over
\(S^2\times S^2\). On the same manifold, Alattar, Corro and
Harvey \cite{ACH} disproved the Klingenberg--Sakai
conjecture by constructing a sequence of metrics \(g_m\) with
\(0<\delta\le\sec_{g_m}\le1\) for a fixed \(\delta>0\) and
with injectivity radii tending to zero.

Guo, Fang and Lu \cite{GFL} also constructed a positively curved
metric on \(S^3\times S^3\), a six-dimensional manifold
with zero Euler characteristic. In a separate construction on
\(S^3\times S^3\), Deng, Hu and Li \cite{DHL} used the motion of
quaternionic moments along the background flats to obtain
positivity where the other terms of the second variation vanish.

The first version of Li and Petersen \cite{LPfirst} treated
\(S^7\times S^7\). Liu and Xu adapted the construction to
\(S^6\times S^6\) \cite{LX6} and obtained the unequal product
\(S^6\times S^7\) \cite{LX67}. Wulle \cite{Wulle} studied the
role of symmetry in dimensions \(2,3,6,7\) for equal factors.
Uniform proof of positive metrics on \(S^n\times S^n\), \(2\le n\le7\) were given by Version~3 of Li and Petersen \cite[Theorem~1.1]{LP}, 
and independently by Liu and Xu
\cite{LXstrong} with strong positive curvature.
For \(S^6\times S^7\), Cavenaghi, Georgiev, Li, Petersen and
Speran\c{c}a \cite{CGLPS} prescribe the round metric on the first
factor as a submersion base.

For projective factors, Liu, Liu and Zhang \cite{LLZ} treat
\(\mathbb{RP}^2\times S^2\). Liu and Xu study
\(S^6\times\mathbb{RP}^6\) and \(S^6\times\mathbb{RP}^7\)
in \cite{LXRP}, and \(\mathbb{CP}^2\times\mathbb{CP}^2\) in
\cite{LXCP}. Liu, Xu and Zhi \cite{LXZ} constructed a positive metric on
\(\mathbb{HP}^2\times\mathbb{HP}^2\), a 16-dimensional manifold. 
To the best of our knowledge, this is the highest-dimensional known example of a product of two closed manifolds admitting positive sectional curvature. 
In both the complex and the
quaternionic cases, the authors preserve the two submersions by
varying only the mixed block of the inverse metric once the base
metrics are fixed. In the present product
the second factor is the twistor space of the first. This gives
us a third submersion and introduces additional zero planes in
the initial curvature calculation.

\paragraph{The dimensions of the fibers.}
The Petersen--Wilhelm conjecture, as stated in
\cite[Introduction]{GR}, predicted that a nontrivial Riemannian
submersion from a closed positively curved manifold would have
fibers of smaller dimension than the base. Gonz\'alez-\'Alvaro
and Guijarro \cite{GG} bound fiber dimension in terms of base
dimension and conjugate radius under a sectional curvature
lower bound. The examples on
\(S^2\times S^2\) in \cite{CGS,LP22} give equality. Jiang
\cite[Corollary~1.2]{Jiang} obtains a strict reversal on
\(S^2\times S^3\), as do \cite{CGLPS} on \(S^2\times S^3\)
and \(S^6\times S^7\). Li and Petersen
\cite[Theorem~1.2]{LP} obtain a round four-sphere as base with
fiber \(S^3\times S^7\). In Corollary~\ref{optimal} the fiber dimension
is six and the base dimension is four. Section~\ref{application}
shows that our two fibers realize both possible diffeomorphism
types of connected fibers of maximal dimension on this total space.

\paragraph{The joint Hopf map.}
Li and Petersen \cite[\S6.4]{LP} obtain submersions from
\(S^7\times S^7\) onto \(S^4\) and onto \(\mathbb{CP}^3\)
by composing a projection with a Hopf map. It is natural to
ask whether applying the quaternionic Hopf map to one coordinate
and the complex Hopf map to the other gives the desired metric
on our product. For their family near its initial metric the
joint map fails the submersion test for every target metric.

Indeed, use the left Hopf actions on \(S^7\subset\mathbb H^2\)
as in \cite[\S6.4]{LP}. The initial inverse metric before the
pullback in \cite[(2.5)]{LP} is, by \cite[(2.1)]{LP},
\[
    |v_1|^2+|v_2|^2+
       2|p_1\wedge v_1+p_2\wedge v_2|^2.
\]
Put \(p_*=(1,0)\), \(x_*=(0,1)\). The covector represented
by \(x_*\) at \(p_*\) in the round identification annihilates
both vertical spaces. Hence \((x_*,x_*)\) at \((p_*,p_*)\)
is the pullback of a covector on the joint target. At
\((\mathbf i p_*,p_*)\) in the same fiber the pullback of that
same covector is \((\mathbf i x_*,x_*)\), by left invariance.
The squared lengths are \(10\) and \(6\), respectively, since
the two simple bivectors agree at the first point and have
orthogonal supports at the second. The involution on the second
factor in \cite[(2.5)]{LP} fixes \(p_*,x_*\), so the inequality
persists after this pullback and, by continuity, for all small
parameters. Pulled-back covectors of a Riemannian submersion
must have constant length along a fiber.

There is also a symmetry restriction on any positive metric
on our product. The main theorem of Krishnan and Wiemeler
\cite{KW} excludes an effective isometric \(T^3\)-action,
since the Euler characteristic is \(8\), whereas their two
possible integral cohomology rings in dimension ten give
\(2\) and \(6\). The construction below uses symmetry in the
intermediate metrics. All the curvature estimates needed for
Theorem~\ref{main} are proved here.

\subsection{Main idea of the proof of Theorem~\ref{main}}\label{idea}

Our starting point is the work of Li and Petersen
\cite[\S\S2--5]{LP}. We use their description of planes by
covectors, minimization transverse to a family of zero planes,
and motion of a common great circle. There is a significant
difference in the initial geometry. On two equal round spheres
the moments of split covectors are simple rotations, and two
such rotations commute precisely when their supports coincide
or are orthogonal. A covector on \(\mathbb{CP}^3\) can give a
rotation of \(\mathbb R^5\) with two distinct nonzero speeds.
We need estimates even when the smaller speed vanishes or the
speeds become equal.

The twistor fibration \(\mathbb{CP}^3\to S^4\) provides the
additional data. A point of the second factor specifies a point
\(n\in S^4\) and an orthogonal complex structure on \(T_nS^4\)
of a prescribed orientation. The first factor supplies a second
point \(p\in S^4\). The proof proceeds in three steps.
\begin{enumerate}
\item In Sections~\ref{metric}--\ref{estimate} we deform the
product by the diagonal action of \(\operatorname{Spin}(5)\)
and classify the zero planes. We perturb the inverse metric using
the twistor data. When computing the second variation, we allow
the first-order error in the commutation equation to vary in a
six-dimensional space independently of eight variables measuring
the tilt of the plane.
\item In Sections~\ref{cert} and \ref{sing} we bound this enlarged
minimum by four polynomial inequalities on closed squares.
Local equations at the intersections of the zero families explain
why this estimate controls all approaching planes. Only the family
associated with a common great circle remains. Its normal Hessian
is positive definite.
\item In Section~\ref{height} the twistor complex structure selects
a three-dimensional real subspace. This reduces the next minimum
to a calculation on \(S^2\times S^2\), with unequal scales on the
two factors. The resulting bound is positive unless two linear
functions of the supporting plane vanish. In Sections~\ref{motion}
and \ref{finish} we move the supporting plane. We construct
a quadratic form on rotations whose second derivative along
this motion is positive wherever the two linear functions vanish.
Its polarization couples the two momenta without changing the
lengths of covectors pulled back from either factor. The same
form works for all relative positions
of the two points on the circle, even when \(p=\pm n\).
\end{enumerate}

The accompanying program \texttt{verify.py} checks the polynomial
identities and inequalities in Sections~\ref{metric}, \ref{cert}, \ref{height}
and \ref{motion}. Each calculation is specified in the text, with
its inputs and intermediate quantities. All arithmetic tests in
the proof are exact. A second calculation using Christoffel
symbols in quotient coordinates is described at the end of
Section~\ref{finish}.

\section{The twistor model and the metric}\label{metric}

The twistor description of the round four-sphere is classical
\cite{AHS}. We give the matrix model used below to fix the scales
of the Hopf map and the rotation algebra. The factors \(2\) and
\(4\) in these identifications enter both curvature computations.
We use the term \emph{cometric} for the inverse of the metric,
viewed as a positive definite quadratic form on the cotangent
bundle. For a cometric \(Q\), its polarization is \(Q(\alpha,\beta)\)
and the associated map to the tangent bundle is \(Q^\sharp\).

\subsection{The rotation convention}
Write \(V=\mathbb R^5\), with orthonormal basis \(e_0,\ldots,e_4\),
and \(S_{ij}=e_i\wedge e_j\) for \(i<j\). Our conventions are
\[
 (a\wedge b)c=\langle a,c\rangle b-\langle b,c\rangle a,\qquad
 \langle U,V'\rangle=-\tfrac12\operatorname{tr}(UV')
 \quad\text{on }\mathfrak{so}(5).
\]
We order the ten pairs \(ij\) lexicographically. On
\(\mathbb H^2=\mathbb R^8\) let \(L_j\), \(1\le j\le4\), denote
left multiplication on \(\mathbb H\) by \(1,\mathbf i,\mathbf j,\mathbf k\),
respectively, in each block where it occurs. Set
\[
 D_0=\begin{pmatrix}1&0\\0&-1\end{pmatrix},
 \qquad D_j=\begin{pmatrix}0&L_j^t\\L_j&0\end{pmatrix},
 \qquad C(S_{ij})=\tfrac12 D_jD_i .
\]
The entries of \(D_0\) denote scalar four-by-four blocks. The symmetric
matrices \(D_i\) satisfy \(D_iD_j+D_jD_i=2\delta_{ij}\operatorname{Id}\).
It follows by multiplication that \(C\) is the spin representation
of the rotation Lie algebra and
\([C(U),D(b)]=D(Ub)\), where \(D(b)=\sum b_iD_i\).
Its image is \(\mathfrak{sp}(2)\). Indeed the ten matrices are
linearly independent skew-adjoint quaternionic maps. We use the
corresponding action of \(\operatorname{Spin}(5)=\operatorname{Sp}(2)\)
on \(V\) and \(\mathbb H^2\).

\subsection{Moments}
Fix a unit imaginary quaternion \(\eta\). The quotient of \(S^7\)
by \(q\mapsto q\exp(s\eta)\) is \(\mathbb{CP}^3\).
Use the unit round metrics to represent a covector at \((p,[q])\)
by \((x,v)\) with
\[
 p\in S^4,\quad q\in S^7,\qquad x\perp p,\quad v\perp q,\ q\eta .
\]
For \(d=\mathbf i,\mathbf j,\mathbf k\) define the following quantities.
\begin{align}
 n_i&=\langle D_iq,q\rangle,\qquad \rho=p\cdot n,\qquad X=p\wedge x,
       &\langle Y,U\rangle&=\langle C(U)q,v\rangle,\label{mom}\\
 \langle J_d,U\rangle&=2\langle qd,C(U)q\rangle,
       &R_d&=\tfrac12\langle qd,v\rangle,\label{twistor}\\
 I_d&=\langle X,J_d\rangle,
       &W_d&=\langle Yn,J_dp\rangle .\label{forms}
\end{align}
Here \(U\in\mathfrak{so}(5)\). We regard \(I,W,R\) as vectors in
\(\operatorname{Im}\mathbb H\) and extend the subscript \(d\) by
linearity, so \(I_\eta=I\cdot\eta\). Under right multiplication of
\(q,v\) by the same unit quaternion, the three components rotate
by conjugation. In particular \(R_\eta=0\) on quotient covectors.

\begin{lemma}\label{spinident}
The map \(q\mapsto n\) takes values in \(S^4\). The map \(J_d\)
annihilates \(n\), and for unit \(d\) it is an orthogonal complex
structure on \(n^\perp\). For any \(v\perp q\), put \(y=Yn\). Then
\begin{equation}\label{spini}
 Y=n\wedge y+J_R,\qquad
 |y|^2+|R|^2=\tfrac14|v|^2,\qquad dn_q(v)=4y .
\end{equation}
For a unit vector \(u\in n^\perp\), \(d\mapsto J_du\) is an isometry
of \(\operatorname{Im}\mathbb H\) onto \(n^\perp\cap u^\perp\).
\end{lemma}
\begin{proof}
The equivariance of \(n\) follows from the commutator identity above.
The action on \(S^7\) is transitive, so it suffices to take
\(q=(1,0)\), for which \(n=e_0\). Write \(v=(r,b)\) with \(r\)
imaginary. Then \(y=b/2\) in the coordinates \(e_1,\ldots,e_4\)
and \(R=r/2\). On that four-space one obtains
\[
 J_{\mathbf i}=-S_{12}+S_{34},\qquad
 J_{\mathbf j}=-S_{13}-S_{24},\qquad
 J_{\mathbf k}=-S_{14}+S_{23}.
\]
These matrices give the asserted isometry and complex structures.
They also give, on \(n^\perp\), the quaternion identities
\begin{equation}\label{quaternion}
        J_d J_{d'}=-\langle d,d'\rangle\operatorname{Id}
                      +J_{d\times d'} ,
\end{equation}
where the cross product has the orientation
\((\mathbf i,\mathbf j,\mathbf k)\). Equivariance transports
these identities to every \(q\).
For \(v=(r,b)\) as above, the four entries
\(\langle Y,S_{0j}\rangle\) are the coordinates of \(b/2\).
On the remaining six basis elements \(Y\) agrees with \(J_{r/2}\).
Moreover \(dn_q(v)_i=2\langle D_iq,v\rangle\), so
\(dn_q(v)=(0,2b)\) at this point. This proves all of
\eqref{spini}, including the factor four.
\end{proof}

The pair \((n,J_\eta)\) determines \([q]\). Indeed the stabilizer
of \(e_0\) acts transitively on the unit quaternions in the first
summand, and equality of \(J_\eta\) leaves precisely the right circle
commuting with \(\eta\). At \(q=(1,0)\), for instance,
every point above \(e_0\) is \((b,0)\) for a unit quaternion \(b\),
and the endomorphism there is \(J_{b\eta b^{-1}}\) in the frame
of Lemma~\ref{spinident}. The map \(b\mapsto b\eta b^{-1}\)
induces the diffeomorphism \(\operatorname{Sp}(1)/S^1\to S^2\).
Equivariance gives a smooth identification on every fiber. This
realizes \(\mathbb{CP}^3\) as the twistor space of \(S^4\), with
the choice of orientation specified by Lemma~\ref{spinident}.

\subsection{The invariant perturbation}
The twistor data give a mixed quadratic form on covectors. Put
\(D'=W-\rho R\) and define
\begin{equation}\label{h}
  \boxed{\quad h=(18\rho-9)I_\eta W_\eta
               +4\langle I,D'\rangle
               +10\langle\eta,I\times D'\rangle .\quad}
\end{equation}
The sign of the last term uses the orientation in
\eqref{quaternion}. Conjugation by a unit quaternion preserves
both the inner product and the oriented cross product. In
particular this expression descends under the right circle.
Every summand has one factor linear in \(x\) and one linear in
\(v\). Products denote ordinary quadratic polynomials, so
\(I_\eta W_\eta\) has bilinear entry \(I_\eta W_\eta/2\)
on the corresponding split arguments. The combination \(D'\)
vanishes on the fast family in Section~\ref{zeros}.

Let \(t=60\), \(Z=X+Y\), and set
\begin{equation}\label{Q}
 Q_\delta=|x|^2+|v|^2+\delta h+t|Z|^2 .
\end{equation}
The part preceding \(t|Z|^2\) also defines a cometric upstairs on
\(S^4\times S^7\), where \(v\perp q\) is arbitrary. In particular
we retain the full three-vector \(R\) upstairs before setting
\(R_\eta=0\) on the quotient. It is invariant
under the diagonal spin action and the right circle. All these forms
are positive definite for sufficiently small \(|\delta|\), by
compactness and positivity at zero.

\subsection{The remaining terms}\label{list}
Write \(P_{ij}=\langle P,S_{ij}\rangle\) for any
\(P\in\mathfrak{so}(5)\). Define two rotations \(A,B\) and a
self-adjoint operator \(T\) on this space by
\begin{equation}\label{TAB}
\begin{aligned}
 A&=S_{01}+S_{23},\qquad B=S_{02}-S_{13},\\
 TP&=\big(P_{04},\,P_{03}+P_{12},\,P_{02},\,P_{01}+P_{14},\\
 &\hspace{12mm}P_{02}-P_{13}-P_{24},\,-P_{12}-P_{34},\,
             P_{04},\,0,\,-P_{12},\,-P_{13}\big).
\end{aligned}
\end{equation}
The entries of \(TP\) are in the lexicographic order fixed above.
Equivalently, \(T\) exchanges the two basis elements in each of
the pairs \(01,04\), \(02,03\), \(02,12\), \(04,14\), with
positive sign, and \(12,13\), \(12,24\), \(13,34\), with negative
sign, adding all seven contributions. Set
\begin{equation}\label{Pmetric}
\begin{split}
 \Psi(P)={}&(P_{01}+P_{23})^2+2P_{23}^2
       +4(P_{01}+P_{23})P_{14}+P_{14}^2\\
   &-P_{03}^2-3P_{03}P_{12}+2P_{03}P_{34}-2P_{04}^2 .
\end{split}
\end{equation}
For two arguments we use the symmetric polarization
\[
   \Psi(X,Y)=\tfrac12\big(\Psi(X+Y)-\Psi(X)-\Psi(Y)\big).
\]
Define two further mixed forms
\begin{equation}\label{heightmetric}
 H=I_\eta\langle A,Y\rangle+W_\eta\langle B,X\rangle,\qquad
 H_2=\tfrac34\rho\langle A,Y\rangle\langle B,X\rangle .
\end{equation}
For \(r,\lambda>0\) put \(u=\lambda r^2\) and fix
\(\varepsilon=10^{-10}\). Define the metric by its inverse
\begin{equation}\label{finalmetric}
\boxed{\begin{aligned}
 Q_{\delta,r}&=Q_\delta+r\langle TZ,Z\rangle,\\
 g^{-1}&=Q_{\delta,r}
       +u\big(H-\lambda\varepsilon\Psi(X,Y)\big)+u^2 H_2 .
\end{aligned}}
\end{equation}
First choose \(\delta>0\) sufficiently small. Then take
\(r,\lambda>0\) sufficiently small for this choice of \(\delta\).
All terms descend under the right circle. Each is real analytic
in local analytic sections of the Hopf map.

For instance, positive definiteness is automatic for
\(|\delta|\le 1/100\), \(|r|,|\lambda|\le 1/10\). Indeed
\(|I|\le|x|\), \(|W|,|R|\le|v|/2\), and \(|Y|\le |v|/\sqrt2\)
by Lemma~\ref{spinident}. Thus \(|h|\le28|x||v|\),
\(|H|,|H_2|\le2|x||v|\), and termwise estimation in
\eqref{Pmetric} gives \(|\Psi(X,Y)|\le24|x||v|\).
The symmetric matrix \(T\) has absolute row sums at most three,
so \(60\operatorname{Id}+rT\) is positive. The cometric is
therefore bounded below by \((|x|^2+|v|^2)/2\) in this range,
and its inverse is analytic. Strict positivity of curvature
will require sufficiently small parameters as above.

\subsection{The two projections and the twistor fibration}\label{submersion}
Use the following metrics on the two factors, specified in the
cotangent coordinates of \eqref{mom},
\begin{equation}\label{basecometric}
 \boxed{\begin{aligned}
 b_r^{-1}(x,x)&=61|x|^2+r\langle TX,X\rangle,\\
 c_r^{-1}(v,v)&=|v|^2+60|Y|^2+r\langle TY,Y\rangle .
 \end{aligned}}
\end{equation}
For \(y'\perp n\), put
\begin{equation}\label{twistorbase}
 \bar b_r^{-1}(y',y')=64|y'|^2+
       r\langle T(n\wedge y'),n\wedge y'\rangle .
\end{equation}

\begin{proposition}\label{submersionprop}
Whenever \eqref{finalmetric} is positive definite,
\(\pi_1,\pi_2\) and \(\nu\) in Theorem~\ref{main} are
Riemannian submersions for \eqref{basecometric} and
\eqref{twistorbase}. Their base metrics are independent of
\(\delta,\lambda\).
\end{proposition}
\begin{proof}
For a surjective linear map \(L:(E,g)\to(F,b)\), the restriction
to \((\ker L)^\perp\) is an isometry precisely when the dual
map \(L^*:(F^*,b^{-1})\to(E^*,g^{-1})\) is an isometry onto
its image. Indeed the metric duals of \(L^*\xi\) span
\((\ker L)^\perp\), and preservation of the cometric is equivalent
by polarization to \(L g^\sharp L^*=b^\sharp\).
We use this criterion as in \cite[\S2]{LP}.

The pullbacks by \(\pi_1\) and \(\pi_2\) have the forms
\((x,0)\) and \((0,v)\). On either subspace
\(h,H,H_2,\Psi(X,Y)\) vanish. On the first subspace \(Z=X\)
and \(|X|=|x|\), and on the second \(Z=Y\). The resulting
restrictions are exactly \eqref{basecometric}. In particular
each depends only on the corresponding base point and covector.

For the twistor projection \(\nu([q])=n\) the pullback of
\(y'\) is represented by \(v=4C(n\wedge y')q\). Indeed,
pairing this vector with a horizontal lift \(v'\) gives
\(4\langle Y(v')n,y'\rangle=\langle dn_q(v'),y'\rangle\)
by \eqref{spini}. It is horizontal for the quaternionic Hopf
map since \(J_d n=0\) for all \(d\). At \(q=(1,0)\) the
matrices give \(R=0,\ Y=n\wedge y'\) and \(|v|^2=4|y'|^2\).
By equivariance these identities hold everywhere. Substituting
in \(c_r^{-1}\) gives \eqref{twistorbase}. Finally
\(61b_r\) and \(64\bar b_r\) converge smoothly to the unit
round metric by inversion on the compact sphere.
\end{proof}

\begin{remark}
For the Fubini--Study metric normalized to holomorphic sectional
curvature four, a covector has squared norm \(|v|^2\). Split it
into the horizontal and vertical components \(v_H,v_V\) for the
twistor map in this metric. By \eqref{spini},
\(|v_H|^2=4|Yn|^2\) and \(|v_V|^2=4|R|^2\).
Since \(|J_R|^2=2|R|^2\), the limiting projective cometric is
\[
          c_0^{-1}(v,v)=16|v_H|^2+31|v_V|^2 .
\]
Thus the construction prescribes a specific deformation of a
twistor metric on the projective factor.
\end{remark}

\paragraph{Choice of coefficients.}
On the initial flats \(D'\) and the oriented cross product in
\eqref{h} allow the first variation to vanish while the minimized
quadratic variation is positive away from the common-circle
family. In the last deformation \(T\) determines the motion
of the supporting plane. The contribution of the polarization
\(-\Psi(X,Y)\) to the curvature on the moving flats is independent
of the relative angle. These choices of coefficients were found
by numerical searches. The proof uses only the displayed rational
data and exact tests of the inequalities they satisfy.

\section{The background metric and the zero planes}\label{zeros}

For a cometric \(Q\) and a covector frame \((\alpha,\beta)\) put
\[
 N_Q(\alpha,\beta)=
 \langle R(U,V')V',U\rangle,\qquad
 U=Q^\sharp\alpha,\quad V'=Q^\sharp\beta .
\]
Here the metric is \(Q^{-1}\), with curvature convention
\(R(U,V')=[\nabla_U,\nabla_{V'}]-\nabla_{[U,V']}\).
The denominator in sectional curvature is the positive Gram
determinant of the frame. We will estimate the numerator in smooth
local frames. Its sign is independent of the frame.

\subsection{The quotient calculation}
Write \(M=S^4\times S^7\) and
\(\widehat Q_\delta=Q_\delta-t|Z|^2\) on \(M\).
The map
\[
 M\times\operatorname{Spin}(5)\longrightarrow S^4\times\mathbb{CP}^3,
 \qquad (p,q,L)\longmapsto (L^{-1}p,[L^{-1}q])
\]
is the quotient for the diagonal left action and the right circle.
Give \(M\) the metric \(\widehat Q_\delta^{-1}\) and the group the
bi-invariant metric \(\langle\, ,\,\rangle/t\). At the identity the
pullback of a covector \(\alpha\) is \((\alpha,-Z_\alpha)\).
Its squared norm is \(Q_\delta(\alpha)\). This is the Cheeger
construction \cite{Cheeger} together with the circle quotient.

For \(i=1,\ldots,10\), let \(U_i\) run through the ordered basis
\(S_{ij}\), and write
\[
 \mathcal E_i=\operatorname{diag}(U_i,C(U_i)),\qquad
 \mathcal E_{11}(p,q)=(0,q\eta),\qquad E_i=\mathcal E_i(p,q).
\]
We use the same letters \(\mathcal E_i\) for the corresponding
linear maps on the full Euclidean space, including
\(\mathcal E_{11}(x,v)=(0,v\eta)\).
Put \(\widehat g=\widehat Q_\delta^{-1}\),
\(\omega_i=\widehat g(E_i,\,\cdot\,)\), and let
\[
 \mathcal G_\delta=(\widehat g(E_i,E_j))_{ij}
                   +\operatorname{diag}(t^{-1}\operatorname{Id}_{10},0).
\]
For \(b\in\mathfrak{so}(5)\) denote by \(\iota b\) its ten coordinates
with a last coordinate zero. For a positive matrix \(G\) write
\(\|l\|_{G^{-1}}^2=l^tG^{-1}l\).

\begin{lemma}\label{oneill}
With \(U=\widehat Q_\delta^\sharp\alpha\),
\(V'=\widehat Q_\delta^\sharp\beta\), and
\(\mathcal B=[Z_\alpha,Z_\beta]\), the following identity holds.
\begin{align}
 N_{Q_\delta}(\alpha,\beta)
   ={}&N_{\widehat Q_\delta}(\alpha,\beta)
          +\tfrac{t^3}{4}|\mathcal B|^2\notag\\
     &+\tfrac34\big\|(d\omega_i(U,V'))_{i=1}^{11}
                        +t\iota\mathcal B\big\|_{\mathcal G_\delta^{-1}}^2 .
 \label{oneillformula}
\end{align}
\end{lemma}
\begin{proof}
The lifts have group components \(-tZ_\alpha,-tZ_\beta\).
The curvature of the bi-invariant metric gives the second term.
The vertical generators have Gram matrix \(\mathcal G_\delta\).
On the group, the dual one-form of a vertical generator is the
corresponding component of \(dL\,L^{-1}/t\). Evaluating its exterior
derivative on the lifts gives \(t\iota\mathcal B\), by the right
Maurer--Cartan equation. The exterior derivatives of the vertical
one-forms on horizontal fields give the negatives of their pairings
with the bracket. Inverting the Gram matrix computes the squared
vertical length of this bracket. O'Neill's formula \cite{ON}
gives \eqref{oneillformula}.
\end{proof}

\subsection{Split frames}
At \(\delta=0\) the first term of \eqref{oneillformula} is the sum
of the squared wedge norms on the two round factors. Thus in a zero
plane both projections of the covector plane have rank one. After a
change of basis we can write
\begin{equation}\label{split}
 \alpha=(x,0),\qquad \beta=(0,v),\qquad |x|=1,\quad |v|=2.
\end{equation}
The bracket condition is \([X,Y]=0\). Conversely, these conditions
imply \(N_{Q_0}=0\), since the exterior derivatives of the undeformed
one-forms have no mixed component on \(M\). We call
\eqref{split} a split frame and a choice of point and covector plane
a flag.

Write \(a=|R|\), \(l=|y|=\sqrt{1-a^2}\). For \(0<a<1\) set
\[
 u_0=y/l,\quad J=J_{R/a},\quad j=Ju_0,\quad
 m=l n-a j,\quad e=a n+l j .
\]
Let \(d\) be any unit vector orthogonal to \(n,u_0,j\). The
orthogonal two-planes of the rotation \(Y\) are the supports of
\[
 P=m\wedge u_0,\qquad Q=d\wedge Jd,\qquad
 Y=P+aQ,\qquad \ker Y=\mathbb R e .
\]
Indeed \(J=u_0\wedge j+d\wedge Jd\) and \eqref{spini} gives the
decomposition. We call the two supports fast and slow, respectively.
To see that this lists the commuting flags, observe that
\(-X^2\) is the orthogonal projection onto
\(E=\operatorname{span}(p,x)\). If \(X,Y\) commute, \(E\) is
\(Y\)-invariant. Conversely, invariance makes \(Y\) block diagonal
on \(E\oplus E^\perp\), and every skew map on \(E\) is a multiple
of \(X|_E\). Hence \(X,Y\) commute. A skew map on a real two-plane
has scalar square, so the plane must be contained in an eigenspace
of \(-Y^2\).
\begin{itemize}
\item For \(0<a<1\), the eigenvalues \(1,a^2,0\) have multiplicities
\(2,2,1\). Thus \(X\), up to sign, is \(P\) or \(Q\).
\item At \(a=0\) the alternatives are the support of \(n\wedge y\)
and any two-plane in its three-dimensional kernel.
\item At \(a=1\), \(Y=J_R\) on \(n^\perp\) and \(Yn=0\). The
possibilities are the complex lines of \(J_R\) in \(n^\perp\).
\end{itemize}

The \emph{aligned family} \(\mathcal C\) consists of the fast flags
with \(a=0\), oriented so that
\begin{equation}\label{aligned}
 X=Y=P,\qquad p,n\in\operatorname{im}P,\qquad
 x=Pp,\quad v=4C(P)q .
\end{equation}
Indeed, for \(P=n\wedge u_0\) the last equality follows at
\(q=(1,0)\) directly from the matrices and hence everywhere by
equivariance. At these flags \(I,W,R\) vanish on both angular
covectors. In fact \(J_d\) kills \(n\) and sends \(Pn\) into
the orthogonal complement of the support for every \(d\).
The aligned family has a convenient smooth parametrization.
Choose an oriented two-plane in \(V\), the two marked unit
vectors \(p,n\) in it, and the twistor point above \(n\).
Equation~\eqref{aligned} gives the corresponding covector plane.
Reversing the orientation changes both signs and leaves the flag
unchanged. Conversely the first covector line determines the
support even if \(p=\pm n\), and the rest of the data are read
off from the point. These inverse operations are smooth after a
local choice of signs. Thus \(\mathcal C\) is a compact embedded
submanifold of dimension \(6+2+2=10\) in the flag bundle of
dimension \(10+2(10-2)=26\).

\subsection{Three systems of representatives}\label{reps}
Let \(b_0,\ldots,b_7\) denote the ordered real basis of \(\mathbb H^2\),
starting with \(1,\mathbf i,\mathbf j,\mathbf k\) in the first
summand. In the following table \(q=b_0\), \(l^2+a^2=z^2+w^2=1\),
and \(l\ge0\). In row \(\mathrm B\) the letter \(a\) is a component
of \(\eta\) and can have either sign. It replaces the unused speed
parameter since \(R=0\) in that row. In rows \(\mathrm S,\mathrm F\)
we have \(0\le a\le1\) and \(m=l e_0-a e_2\).
\begin{equation}\label{table}
\begin{array}{@{}ccccc@{}}
 \toprule
 &v/2& \eta &p&x\\ \midrule
 \mathrm B& b_4&(a,lz,lw)& e_3&-e_4\\
 \mathrm S& l b_4-a b_1&(0,z,w)& e_3&-e_4\\
 \mathrm F& l b_4-a b_1&(0,1,0)&z m+w e_1&z e_1-w m\\
 \bottomrule
\end{array}
\end{equation}

To verify completeness, first move \(q\) to \(b_0\) by the spin
action. One may change quaternionic coordinates on the right,
simultaneously conjugating \(\eta\). This gives an isometry between
the corresponding quotient models for \(Q_\delta\). The stabilizer
of \(q=b_0\) in this enlarged action acts on the imaginary part of
the first quaternion by conjugation and on the second by an
independent left multiplication and the same right multiplication.
More explicitly, on \((r,b)\) the stabilizer acts as
\[
           (r,b)\longmapsto (h r h^{-1},\,k b h^{-1})
           \qquad (h,k\in\operatorname{Sp}(1)),
\]
and sends \(\eta\) to \(h\eta h^{-1}\). In this change of model
both the right circle and its horizontal covectors are carried
to the corresponding objects for the new \(\eta\).
We can therefore put \(v/2=l b_4-a b_1\) when \(a>0\).
The condition \(R_\eta=0\) then forces \(\eta=(0,z,w)\).
When \(0<a<1\), we have \(u_0=e_1\), \(J=-J_{\mathbf i}\)
and \(j=e_2\). The slow plane is spanned by \(e_3,e_4\). Keeping
\(k=h\) and letting \(h\) commute with \(\mathbf i\), we obtain
all rotations of this plane. We can make \(p=e_3\) and leave
the angle in \(\eta\) free. For the fast plane
we can use this rotation to arrange \(\eta=(0,1,0)\).
When \(a=0\), the full conjugation group on the imaginary part is
available to place a slow frame as in row \(\mathrm B\). For an
aligned frame it instead puts \(\eta\) at \((0,1,0)\), leaving
the angle of \(p\) as in row \(\mathrm F\). When
\(a=1\), the independent left multiplication on the second quaternion
places any chosen unit vector of a complex line at \(e_3\).
Signs of the split covectors are immaterial. This also proves the
claims at the endpoints of the table.

\section{The estimate transverse to the zero planes}\label{estimate}

\begin{proposition}\label{firststage}
For all sufficiently small \(\delta>0\), \(Q_\delta^{-1}\) has
nonnegative sectional curvature. Its zero flags are precisely
\(\mathcal C\), and the Hessian of sectional curvature is positive
definite normal to \(\mathcal C\).
\end{proposition}

We prove the proposition in this section and the next two sections.
The issue is that nearby planes can have smaller curvature than the
initial zero plane, and the number of independent first-order
commutation equations can change. Throughout the proof we work
on the Grassmann bundle of covector two-planes. Duality by a
cometric is a smooth bundle diffeomorphism to the tangent
Grassmann bundle. At a critical zero, a change of frame multiplies
the Hessian of the numerator by the square of the change-of-basis
determinant. Thus the assertion about the normal Hessian is
independent of these conventions.

\subsection{Variation at a flat surface}\label{critsec}

We recall a fact used in the minimization argument of
Li and Petersen \cite[\S3]{LP}. It is useful also for intermediate
metrics whose curvature sign is still undetermined.

\begin{lemma}\label{criticalflat}
At a tangent plane of a totally geodesic flat surface the sectional
curvature is zero and critical as a function of the point and plane.
Let \(s_1,s_2\) be affine coordinates on the surface, and let
\(\alpha_i\) be the metric duals of their coordinate fields.
Under a cometric variation \(Q+\epsilon H+O(\epsilon^2)\) the
first derivative of the numerator in this frame is
\[
   \tfrac12\big(\partial_1^2 H_{22}+\partial_2^2 H_{11}
                       -2\partial_1\partial_2 H_{12}\big),
      \qquad H_{ij}=H(\alpha_i,\alpha_j).
\]
\end{lemma}
\begin{proof}
The Gauss and Codazzi equations give zero for all components of
the curvature tensor with three tangent entries. This kills the
derivative under a variation of the plane at the point. Motion
of the point within the surface also gives zero. For a normal
motion extend its initial vector to a normal variation of a
surface patch. The derivative of the induced metric is the pairing
of the variation field with minus twice the second fundamental
form, hence zero identically on the patch. Its intrinsic curvature
is consequently stationary. The second fundamental form contributes
only quadratically in the Gauss equation. This handles the normal
point derivative as well, since the extra variation of the plane
has already been treated. The same conclusions hold for the
numerator by multiplication by the squared area.

For a variation of the ambient cometric, the derivative of the
induced metric on the fixed patch is \(k_{ij}=-H_{ij}\), by the
derivative of matrix inversion. The initial metric coefficients
are constant. Differentiating the intrinsic curvature formula at
a constant metric gives
\(\partial_1\partial_2 k_{12}-
(\partial_1^2 k_{22}+\partial_2^2 k_{11})/2\). The Gauss equation
again has no linear correction, and criticality permits any
continuation of the original frame. This proves the formula.
\end{proof}

\subsection{The variables in the quadratic form}
Work first at a commuting split frame \((\alpha,\beta)\). Nearby
covector planes have local frames of the form
\[
 \alpha'=(x,\xi),\qquad \beta'=(z_0,v),\qquad
 z_0\perp p,x,\qquad \xi\perp q,v,q\eta ,
\]
where the split data also vary and keep their norms. Indeed, diagonalize
the squared projection onto the first summand relative to the product
inner product on the plane. Its two eigenvalues are distinct near a
split plane. Rescaling the two eigenvectors gives this frame. Orthogonality
for the restricted projection form gives \(z_0\perp x\).
Orthogonality for the product inner product then gives
\(\xi\perp v\). These tilts have dimensions \(3\) and \(5\),
while the split data have dimension \(10+3+5=18\).

Denote an infinitesimal tilt by \(d=(z_0,\xi)\) and put
\[
 \mathcal T(d)=[X,p\wedge z_0]+[Y(\xi),Y],\qquad
 \langle Y(\xi),U\rangle=\langle C(U)q,\xi\rangle .
\]
Allow an \emph{independent} variable \(b\) in the six-dimensional
space \(E\wedge E^\perp\), where \(E=\operatorname{span}(p,x)\).
This space contains \([X,Y]\) also for noncommuting split
data, since \([X,Y]=-(Yp)\wedge x-p\wedge(Yx)\) and the component
of \(Y\) in \(\mathfrak{so}(E)\) commutes with \(X\). Set \(G=\mathcal G_0\) and
\[
 V_i(d)=2\langle\mathcal E_i(x,0),(z_0,0)\rangle+
          2\langle\mathcal E_i(0,\xi),(0,v)\rangle .
\]

Let \(C_1,C_2\) be the coefficients of \(\delta,\delta^2\) in
\(N_{\widehat Q_\delta}\) on \(M\), before either quotient. At the
split frame write
\[
 K=C_1(\alpha,\beta),\qquad D_2=C_2(\alpha,\beta),\qquad
 L(d)=\left.\frac{d}{ds}\right|_{0}
 C_1\big((x,s\xi),(s z_0,v)\big).
\]
Let \(m_i\) be the coefficient of \(\delta\) in
\(d\omega_i(\widehat Q_\delta^\sharp\alpha,
\widehat Q_\delta^\sharp\beta)\) at this frame. For a vector
\(c\in E\wedge E^\perp\), define
\begin{align}
 \mathcal Q(d,b)={}&|z_0|^2+4|\xi|^2+L(d)+D_2+\langle c,b\rangle
             +\tfrac{t^3}{4}|b+\mathcal T(d)|^2\notag\\
    &+\tfrac34\|V(d)+m+t\iota(b+\mathcal T(d))\|^2_{G^{-1}} .
 \label{quadratic}
\end{align}
Its quadratic part is positive definite in \((d,b)\), as is seen
from the three terms involving \(|z_0|^2,|\xi|^2\) and
\(|b+\mathcal T(d)|^2\). When the bracket has differential of
rank below six, a first-order motion of a split frame cannot
produce an arbitrary \(b\). Enlarging the minimization to all
six components can only decrease the minimum. The advantage is
a nonsingular matrix of the same size at all flags.

\begin{lemma}\label{bound}
At every flag in \eqref{table} there is a vector \(c\) such that,
on the manifold of split data,
\begin{equation}\label{differential}
 K=0,\qquad dK=\langle c,d[X,Y]\rangle
\end{equation}
at that flag. With this choice, for every \(d,b\) one has
\begin{equation}\label{uniform}
 \mathcal Q(d,b)\ \ge\ \frac18
 \begin{cases}
  1&\text{in rows \(\mathrm B,\mathrm S\)},\\
  a^2&\text{in row \(\mathrm F\)} .
 \end{cases}
\end{equation}
\end{lemma}

The proof is in Section~\ref{cert}. A choice of sign of the
angular covectors in \eqref{split} is implicit in this assertion.
If a sign is reversed we use the induced changes of signs on the
tilt and bracket variables. The numerator and its minimum are
unchanged.

\subsection{Rescaling a moving flag}\label{rescale}
We record the precise relation
between this estimate and a moving flag. Suppose split data tend to a
commuting frame, the tilts divided by \(\delta\) tend to \(d\), and
the split brackets divided by \(\delta\) tend to \(b\). Provided
\begin{equation}\label{splitlittle}
 K=\langle c,[X,Y]\rangle+o(|[X,Y]|)
\end{equation}
for the approaching split data, with \(c\) at the limiting frame,
we have
\begin{equation}\label{scaled}
 \lim_{\delta\to0}\delta^{-2}N_{Q_\delta}(\alpha',\beta')
                      =\mathcal Q(d,b).
\end{equation}
Indeed, the product numerator at \(\delta=0\) is exactly the sum of
the two squared wedge norms. The first variation gives
\(\langle c,b\rangle+L(d)\) after scaling. The full commutator is
the split commutator plus \(\delta\mathcal T(d)+o(\delta)\).
At a split frame the unperturbed exterior derivatives in
\eqref{oneillformula} vanish, and their linearization in the tilts is
\(V(d)\). More explicitly, on dividing the exterior derivative
vector by \(\delta\) one obtains \(V(d)+m+o(1)\), since the
unperturbed vector vanishes on the entire split locus. The matrix
\(\mathcal G_\delta^{-1}\) tends to \(G^{-1}\) at the limiting
flag. This proves \eqref{scaled}. Section~\ref{sing} will establish
\eqref{splitlittle} even at a rank drop.

\section{Exact calculation of the quadratic bound}\label{cert}

This section proves Lemma~\ref{bound}. The largest determinant used
for this estimate has order \(26\). We give a calculation in
polynomial arithmetic so that the estimate can be checked without
locating extrema of a rational function.

\subsection{The first variation on a product of circles}
For any split frame, vary \(p,q\) independently on the two great
circles
\[
  p(s)=p\cos s+x\sin s,\qquad
  q(t')=q\cos(2t')+\tfrac12 v\sin(2t').
\]
Use their velocities as the respective angular covectors in the
round product. Then \(X,Y,R\) are constant. If
\(h_{ij}\) are the entries of \(h\) on this frame, then
\begin{equation}\label{variation}
 K=\tfrac12\big(\partial_s^2 h_{22}
       +\partial_{t'}^2 h_{11}-2\partial_s\partial_{t'}h_{12}\big).
\end{equation}
In fact the two circles give a totally geodesic flat. The first
variation of the induced metric has entries \(-h_{ij}\), and the
second fundamental form enters the Gauss equation quadratically.
The flat plane is critical for the product curvature, so one may
use the indicated tangent frame in the variation.

Since \(h\) is mixed, \(h_{11}=h_{22}=0\) on the entire
patch. We verify that \(h_{12}\) is independent of \(t'\) at
every commuting split frame.

\paragraph{Fast support.}
In \(\mathrm F\) one has \(I(\alpha)=R(\beta)\),
\(W(\beta)=\rho R(\beta)\) and \(I_\eta(\alpha)=W_\eta(\beta)=0\).
In fact for \(0<a<1\) use \(X=m\wedge u_0\) to obtain
\(\langle J_d m,u_0\rangle=\langle d,R\rangle\). Writing \(p\)
in the basis \(m,u_0\) then gives \(W=\rho R\), since
\(\rho=l\langle p,m\rangle\) and \(Yn=l u_0\).
These identities persist along the two circles. The first
momentum is constant, the fast support of the constant \(Y\)
is unchanged and the same calculation applies at each point.
Thus both \(D'\) and \(I_\eta\) vanish on the respective split
arguments. In particular \(h_{12}=0\). The endpoints follow
by continuity.

\paragraph{Slow support.}
In \(\mathrm S\) take \(0<a<1\). Here \(\rho=0\),
\(I=R/a\) on \(\alpha\) and \(I_\eta=0\). The oriented term
in \eqref{h} need not vanish. Its constancy in \(t'\) follows
from the two rotations in the identity
\begin{equation}\label{roundq}
 q(t')=\exp(4t'C(Y))q\exp(-2t'R).
\end{equation}
Indeed at any twistor lift \(4C(Y)q=v+2qR\), by
\eqref{spini} and \(C(J_R)q=qR\), the latter verified at
\((1,0)\) and extended by equivariance. The great circle has
constant \(Y,R\), so its differential equation integrates to
\eqref{roundq}. In particular \(n(t')=\exp(4t'Y)n\).
The support of \(X\) is perpendicular to the fast plane and to
\(\ker Y\), and \(Y\) acts there by \(J_R\).

Hold \(p(s)\) fixed when varying \(t'\). In the initial
twistor frame the transformed component of \(W\) is
\[
   W_d(t')=\big\langle Yn,\,
       J_{\exp(-2t'R)d\exp(2t'R)}\exp(-4t'Y)p(s)\big\rangle .
\]
This follows by equivariance of the left action and conjugation
under the right action in \eqref{roundq}. For \(d\perp R\),
\eqref{quaternion} gives
\[
   J_{\exp(-2t'R)d\exp(2t'R)}\exp(-4t'Y)p(s)
     =e^{-2t'J_R}J_d e^{-2t'J_R}p(s)=J_d p(s),
\]
using anticommutation in the last equality. The component along
\(R\) vanishes because \(J_R p(s)\) is in the slow plane.
Thus \(W\) and \(I\) are constant in \(t'\), which proves
the claim on this row, including the endpoints by continuity.

\paragraph{Kernel support.}
In \(\mathrm B\), \(R=0\) and \(p(s),x(s)\in\ker Y\).
The left rotation in \eqref{roundq} fixes this plane pointwise
and the right factor is the identity. Thus \(I,W,\rho\) are
constant in \(t'\). This proves \(K=0\) in all three rows.

\subsection{The linear functional of the bracket}\label{cvector}
Let \((g_1,g_2,g_3)\) be \((e_0,e_1,e_2)\) in rows
\(\mathrm B,\mathrm S\), and \((a e_0+l e_2,e_3,e_4)\) in
\(\mathrm F\). Write \(c\) in the ordered orthonormal basis
\[
 p\wedge g_i\ (1\le i\le3),\qquad x\wedge g_i\ (1\le i\le3).
\]
In this basis we use the following vectors.
\begin{equation}\label{ccoords}
\begin{array}{@{}crrr@{}}
 \toprule
 &c_{\mathrm B}&c_{\mathrm S}&c_{\mathrm F}\\ \midrule
 1&36laz&0&0\\
 2&20a-18l^2wz&-18lwz&0\\
 3&0&0&0\\
 4&36lwa&0&0\\
 5&10-18a^2-18l^2z^2&l(10-18z^2)&0\\
 6&0&0&0\\
 \bottomrule
\end{array}
\end{equation}
For an explicit verification of \eqref{differential}, hold \(q\)
fixed. In row \(\mathrm B\) use the following orthonormal basis of
\(\{q,q\eta,v\}^{\perp}\).
\[
 f_1=l b_1-a(zb_2+wb_3),\qquad f_2=-w b_2+z b_3,\qquad
 (f_3,f_4,f_5)=(b_5,b_6,b_7).
\]
In rows \(\mathrm S,\mathrm F\) replace \(f_1\) by
\(l b_1+a b_4\). In \(\mathrm F\) also replace \(f_2\) by \(b_3\).
Differentiate \eqref{variation} in the eleven directions
\[
  (\dot p,\dot x,\dot v)=(g_i,0,0),\quad (0,g_i,0),\quad (0,0,f_j).
\]
The derivatives of the bracket to be paired with \eqref{ccoords}
are, respectively,
\[
 [g_i\wedge x,Y],\qquad [p\wedge g_i,Y],\qquad [X,Y(f_j)] .
\]
Substitution of \eqref{h} gives \eqref{differential}. For clarity,
one can carry out the differentiations by adjoining a variable
\(\epsilon\) with \(\epsilon^2=0\), replacing \(p,x,v\) by their
first-order variations, and retaining the coefficient of \(\epsilon\)
after \eqref{variation}. In detail, let \(P,Q\) denote the
two varied marks along the circles, and \(X,Y,R\) the varied
moments, constant along those circles. For the mixed derivative
use \(P=p+sx+\epsilon(\dot p+s\dot x)\),
\(Q=q+t'(v+\epsilon\dot v)\), with \(s^2=(t')^2=0\).
Take the coefficient of \(\epsilon st'\) in
\[
 -\tfrac12\left((18\rho-9)I_\eta W_\eta+
                 4 I\cdot D'+10\eta\cdot(I\times D')\right)
\]
using these marks and moments. This polynomial rule includes
the factor \(1/2\) from polarization. The resulting eleven entries
equal the inner products of the displayed brackets with the
columns of \eqref{ccoords} after reducing the two circle relations.
The functions \texttt{splitgrad} and
\texttt{splitdiff} in the accompanying script perform these two
computations. An in-plane rotation of \(p,x\) remains in the zero
family. Variations of \(q\) can be removed by the transitive spin
action, whose orbit directions give zero on both sides at a
commuting frame. This accounts for all split directions.

\subsection{Entries of the second variation}\label{jets}
We supply the derivative formulas for building \eqref{quadratic}.
Use orthographic coordinates centered at each point of the two unit
spheres upstairs. In these coordinates the round cometric on a
sphere is \(\operatorname{Id}-y y^t\) at the coordinate \(y\).
Identify covectors and vectors at the origin. Lowercase subscripts
on \(\partial\) denote constant directional derivatives in this
chart. Write
\[
 \begin{gathered}
 A_1=h^\sharp\alpha,\quad A_2=h^\sharp\beta,\quad
 H_1=d h_{12},\\
 J_{ij}=\partial_{\alpha_i}(h^\sharp\alpha_j),\qquad
 (\alpha_1,\alpha_2)=(\alpha,\beta).
 \end{gathered}
\]
Here the entries \(h_{ij}\) use constant chart covectors. The letters
\(J_{ij}\) in this calculation denote derivatives, distinct from
the twistor endomorphisms \(J_d\). Since \(h_{11}=h_{22}=0\)
identically, the relevant second derivatives on split pairs are
\[
 M_1(w')=-\partial_{\beta,w'}^2 h_{12},\qquad
 M_2(w')=-\partial_{\alpha,w'}^2 h_{12}.
\]
With \(\zeta=(z_0,0)\), \(\nu=(0,\xi)\), the required formulas are
\begin{align}
 L(d)={}& M_1(\nu)+M_2(\zeta)+4\langle \nu,A_1\rangle
                               +\langle\zeta,A_2\rangle\notag\\
  &+\partial_{\beta,\beta}^2 h(\alpha,\nu)
       +\partial_{\alpha,\alpha}^2 h(\beta,\zeta),\label{Lformula}\\
 D_2={}&-2h_{12}^2+M_1(A_1)+M_2(A_2)
       -\tfrac12\langle H_1,J_{12}+J_{21}\rangle\notag\\
     &+\tfrac14\big(|H_1|^2-3|J_{12}-J_{21}|^2\big),\label{Dformula}\\
 m_i={}&\langle\mathcal E_i A_1,\beta\rangle-
          \langle\mathcal E_i A_2,\alpha\rangle-
          \langle E_i,J_{12}-J_{21}\rangle .\label{mformula}
\end{align}
In \eqref{mformula} lift the vectors at the origin back into the
ambient Euclidean spaces.

Here is a derivation. For gradients \(U,V'\) of linear coordinate
functions, let \(F_0=|U|^2\), \(G_0=|V'|^2\),
\(H_0=\langle U,V'\rangle\). The curvature formula for gradients
\cite{MMM,LP} reads
\begin{align}
 N={}&\tfrac12\big(U^2G_0+(V')^2F_0-(UV'+V'U)H_0\big)\notag\\
   &+\tfrac14\big(|dH_0|^2-\langle dF_0,dG_0\rangle
                                    -3|[U,V']|^2\big).\label{gradient}
\end{align}
It follows by using \(2\nabla_U U=\nabla F_0\) and
\(2\nabla_U V'=\nabla H_0+[U,V']\) in the curvature identity, together
with the formulas interchanging the fields. In the first line the
terms with two ordinary derivatives of the cometric are
\[
 \tfrac12\left(\partial_{U,U}^2 G_0+\partial_{V',V'}^2 F_0
                       -2\partial_{U,V'}^2 H_0\right),
\]
where the directions in these Hessians are held constant.
The contribution from the round cometric's second derivatives, for
arbitrary covectors \(\alpha',\beta'\) and duals \(U,V'\), is the
sum over the two summands of
\[
 -(\beta'\cdot U)^2-(\alpha'\cdot V')^2+
   (\alpha'\cdot U)(\beta'\cdot V')+
   (\beta'\cdot U)(\alpha'\cdot V').
\]
All four pairings in each summand use its own components. Its mixed
tilt and metric derivative is
\(4\langle\nu,A_1\rangle+\langle\zeta,A_2\rangle\) and its pure
quadratic coefficient at a split frame is \(-2h_{12}^2\).
Inserting \(U=\alpha+\delta A_1+O(\delta^2)\),
\(V'=\beta+\delta A_2+O(\delta^2)\) in the second derivatives of
\(\delta h\) gives the \(M_i\) terms. The tilt also changes one
covector argument in \(h\), producing the two remaining derivatives
in \eqref{Lformula}. The terms involving \(h(\beta,\nu)\) or
\(h(\alpha,\zeta)\) vanish because their two arguments belong
to the same summand. There is no term of order \(\delta^2\)
in the cometric.
First derivatives of the round cometric vanish at the origin.
Differentiating the directions in the first line of \eqref{gradient}
and expanding its second line now gives the terms in
\(H_1,J_{12},J_{21}\) in \eqref{Dformula}. Finally differentiate the duals of the vertical
fields, using \(\widehat g=\operatorname{Id}-\delta h+O(\delta^2)\)
at the origin. The derivatives of \(h\) give the last term of
\eqref{mformula}, and the derivatives of the linear action give
the first two terms. This proves all three formulas.

\subsection{The determinant and its sign}
We complete the proof of Lemma~\ref{bound}. In order, let \(v_*\)
consist of the three coefficients of \(z_0\) in the \(g_i\), the
five coefficients of \(\xi\) in the \(f_j\), the six coefficients of
\(b\) in the basis used for \(c\), and a last coordinate \(1\).
Let \(D_*\) be the symmetric matrix representing the first line of
\eqref{quadratic}, homogenized with this last coordinate. Define
the \(15\)-by-\(11\) matrix \(F_*\) by
\[
 F_*^t v_*=V(d)+m+t\iota(b+\mathcal T(d)).
\]
Form the bordered matrix and two determinants
\begin{equation}\label{bordered}
 \mathcal M=\begin{pmatrix}D_*&F_*\\F_*^t&-4G/3\end{pmatrix},
 \qquad N_*=-\det\mathcal M,\qquad
 D_0^*=-\det\mathcal M_{\widehat{15}} ,
\end{equation}
where the hat deletes row and column \(15\), numbering from one.
Taking the Schur complement of \(-4G/3\) adds the last line of
\eqref{quadratic}. Its leading fourteen-by-fourteen block is positive
definite. Thus \(D_0^*>0\) since the negative block has odd size.
A second Schur complement, this time in the fourteen variables,
gives
\[
                  \min_{d,b}\mathcal Q(d,b)=N_*/D_0^* .
\]

To prove \eqref{uniform}, reduce in the ring
\[
      \mathbb Q[l,w,a,z]/(l^2+a^2-1,w^2+z^2-1).
\]
Define the three differences
\[
 P_{\mathrm B}=N_*-D_0^*/8,\quad
 P_{\mathrm S}=N_*-D_0^*/8,\quad
 P_{\mathrm F}=N_*/a^2-D_0^*/8
\]
using the determinant pair in the respective row. In the last
row \(N_*\) is divisible by \(a^2\), so the divided expression
is a polynomial also at \(a=0\).

The oriented cross product introduces terms in \(P_{\mathrm B}\)
that are odd in \(w\). With
\(P_{\mathrm B}'(l,w,a,z)=P_{\mathrm B}(l,-w,a,z)\), form
\[
     P_+=\tfrac12(P_{\mathrm B}+P_{\mathrm B}'),\qquad
     P_\times=P_{\mathrm B}P_{\mathrm B}' .
\]
The positivity of \(P_+\) and \(P_\times\) implies that the
two real numbers \(P_{\mathrm B},P_{\mathrm B}'\) have positive
sum and positive product, hence are both positive. This tests
both orientations without choosing a sign of a square root.

After reduction, \(P_+,P_\times,P_{\mathrm S},P_{\mathrm F}\)
are polynomials in \(s=a^2,\ t'=z^2\). For any one of these
polynomials \(P_*=\sum p_{ij}s^i(t')^j\), its coefficients
in the tensor product Bernstein basis of degree ten in each
variable are
\begin{equation}\label{bern}
 b_{uv}=\sum_{i\le u,\,j\le v}p_{ij}
 \frac{\binom ui\binom vj}{\binom{10}i\binom{10}j},
       \qquad 0\le u,v\le10.
\end{equation}
The exact minima can be written using the three rational numbers
\[
\begin{aligned}
  m_1&=1065275724849746089625012300624691200000/729,\\
  m_2&=5827093839412801410240647247966502912000000/729,\\
  m_3&=2611474850689185648479515443200000000/9 .
\end{aligned}
\]
\begin{center}
\small
\begin{tabular}{@{}cccc@{}}
\toprule
Polynomial & Bidegree & Index of a least \(b_{uv}\) & \(\min b_{uv}\)\\
\midrule
\(P_+\)&\((4,4)\)&\((10,0)\)&\(m_1\)\\
\(P_\times\)&\((8,8)\)&\((10,0)\)&\(m_1^2\)\\
\(P_{\mathrm S}\)&\((5,4)\)&\((6,0)\)&\(m_2\)\\
\(P_{\mathrm F}\)&\((8,3)\)&\((0,10)\)&\(m_3\)\\
\bottomrule
\end{tabular}
\end{center}
For completeness, put \(B_{u,10}(s)=\binom{10}{u}s^u(1-s)^{10-u}\).
The binomial theorem gives
\[
  \sum_{u=i}^{10}\frac{\binom ui}{\binom{10}i} B_{u,10}(s)
  =s^i\sum_{k=0}^{10-i}\binom{10-i}k s^k(1-s)^{10-i-k}
  =s^i .
\]
Applying this identity in both variables proves \eqref{bern}.
The tensor products of the basis functions on the closed square
are nonnegative and sum to one. The table therefore proves
\eqref{uniform}, including at \(a=0\) by continuity.

\paragraph{Reproducing the arithmetic.}
The following are complete instructions for generating the entries
of \eqref{bordered} and the table. They also specify the calculation
independently of the implementation.
\begin{enumerate}
\item Work over
\(\mathbb Q[l,w,a,z]/(l^2+a^2-1,w^2+z^2-1)\) with the frames
in \eqref{table}. To evaluate the linear forms \(I_i,W_i,R_i\)
on constant covectors, project the following ambient vectors onto
the fixed tangent frame at the chart center,
\[
 (J_i p,0),\qquad (0,C(n\wedge J_i p)q),\qquad (0,qi/2),
 \qquad i=\mathbf i,\mathbf j,\mathbf k .
\]
This projection is the differential of the orthographic chart.
Use \eqref{h} on the resulting entries. More explicitly, in
the ordered variables \(I,W,R\) the only upper triangular
blocks of the symmetric matrix of \(h\) that can be nonzero are
\[
 \begin{aligned}
   K_{I,W}&=\tfrac12\big((18\rho-9)\eta\eta^t+4\operatorname{Id}
                                               +10C_\eta\big),\\
   K_{I,R}&=-\tfrac12\rho\big(4\operatorname{Id}+10C_\eta\big),
                \qquad C_\eta b=b\times\eta .
 \end{aligned}
\]
Use their transposes in the opposite blocks.
\item For each required pair of directions \(U,V'\), take the
coefficient of \(s_1s_2\) with \(s_1^2=s_2^2=0\). For example, in
the first summand substitute
\[
 p+s_1 U_p+s_2 V'_p-s_1s_2\langle U_p,V'_p\rangle p
\]
and make the identical substitution in the second summand.
The first derivatives are the coefficients of \(s_i\).
This gives all inputs of
\eqref{Lformula}--\eqref{mformula}. Use \eqref{ccoords} for the
split contribution.
\item Permute both axes of \(\mathcal M\) to put the last eleven
indices first and index \(15\) last. Start with previous pivot
\(d=1\). At pivot \(p_*=M_{kk}\), replace the trailing entries by
\[
           M_{ij}\longleftarrow
              (p_* M_{ij}-M_{ik}M_{kj})/d\qquad(i,j>k)
\]
and set \(d=p_*\). This is the fraction-free elimination of Bareiss \cite{Bareiss}. All pivot
minors before the final scalar are nonzero by the two definiteness
statements following \eqref{bordered}. The last two pivots are
\(-D_0^*\) and \(-N_*\). Reduce the two square relations after
multiplication. For division one may multiply numerator and
denominator by the conjugate of the denominator under
\(l\mapsto-l\) and then \(w\mapsto-w\). Ordinary polynomial
division now suffices. All the indicated divisions are exact. Indeed the ring has the
unique normal form \(p_0+l p_1+w p_2+lw p_3\) over
\(\mathbb Q[a,z]\). It is a domain, as is also seen by using
the rational parametrization of each circle on a dense open set.
The determinantal identity for the elimination step gives a
quotient in this ring. Multiplying by the two conjugates makes
the divisor a polynomial in \(a,z\), so coefficientwise division
in this normal form recovers the quotient.
\item Extract the even coefficients and apply \eqref{bern}.
The companion script checks the divisions, the vanishing of the
other coefficients and the positivity of all \(484\) coefficients.
\end{enumerate}
This completes the proof of Lemma~\ref{bound}. \hfill\(\square\)

\section{Uniformity at the intersections of the zero families}\label{sing}

We justify the replacement of the first variation by the functional
of the bracket in \eqref{splitlittle}. This is needed because the
limits of rescaled brackets at a singular flag need not belong to
the image of its differential.

\subsection{A division argument}
We use the following elementary observation in smooth local
coordinates \((y_0,U,V',s)\), with \(s\) denoting any remaining
parameters. Suppose that a smooth vector \(\mathcal B\) and a
smooth scalar \(K\) vanish when \(y_0=0\) and either \(U=0\) or
\(V'=0\). Assume near the point \(y_0=U=V'=0\) that
\begin{equation}\label{comparison}
 |\mathcal B|\asymp |y_0|+|U|\,|V'|.
\end{equation}
Suppose \(dK=\langle c_*,d\mathcal B\rangle\) at this point, and
along \(y_0=V'=0\) with \(U\ne0\) the same equation holds with
\(c(U)\to c_*\) as \(U\to0\) at the fixed remaining parameters.
Then
\[
             K-\langle c_*,\mathcal B\rangle=o(|\mathcal B|).
\]
Indeed, write the difference as \(F\). By \(dF=0\) at the central
point, setting \(y_0=0\) changes \(F\) by \(o(|y_0|)\).
At \(y_0=0\) two integrations of mixed derivatives express it as
\(\sum U_i V'_j F_{ij}(U,V',s)\) with \(F_{ij}\) continuous and
equal at the center to the mixed partial derivatives. At
\(y_0=V'=0\) we have
\[
 d_{V'}F=(c(U)-c_*)\cdot d_{V'}\mathcal B=o(|U|)
\]
by smoothness and the vanishing of \(d_{V'}\mathcal B\) at \(U=0\).
For each \(i\), set \(U=t e_i\), divide by \(t\), and let \(t\)
tend to zero at the fixed remaining parameters. This gives
\(\partial_{U_i}\partial_{V'_j}F=0\) at the central point for
every \(j\). Continuity of the integrated coefficients then gives
\(F(0,U,V',s)=o(|U|\,|V'|)\) also for varying \(s\). This proves the
claim, including along sequences where the two variables tend to
zero at different rates.

Here and below \(f\asymp g\) for nonnegative functions means that
each is bounded by a fixed positive multiple of the other on the
chosen neighborhood. In our application
\(\mathcal B=[X,Y]\) is the split bracket.
For a regular zero with differential of rank six, use its six
coordinates in a smooth frame for \(E\wedge E^\perp\) as transverse
coordinates. Ordinary integration and \eqref{differential} give
\eqref{splitlittle}. We now check the rank and the local models at
the remaining points.

\subsection{When the smaller speed vanishes}\label{small}
For \(0\le |R|<1\) near any fixed value strictly below one, the
fast plane and its three-dimensional orthogonal complement vary
smoothly. This holds also at \(R=0\), since \(m=l n-J_Ru_0\).
Near a fast zero, express \(E\) as a graph over the fast plane.
The off-diagonal part of the invariance condition has linearization
\(D\mapsto Y_{\rm slow}D-DY_{\rm fast}\), where
\(Y_{\rm slow}\) here denotes the restriction to the three-space.
This is invertible, since the two restrictions have disjoint complex
spectra. The graph coordinates thus give six independent equations.

Near a slow zero, let \(H'\) be the three-space orthogonal to the
fast plane. Write \(E\) as a graph over a two-plane in \(H'\)
with four graph coordinates \(L'\). The projection of the bracket
onto the mixed block between the fast plane and \(H'\) controls
\(|L'|\). To see this, the mixed part of \(X\) has norm comparable
to \(|L'|\), and taking its commutator with \(Y\) is invertible
on the full mixed block by the same spectral argument. Projecting
\(X\) onto \(H'\) gives the unit rotation of its projected plane
times a smooth factor bounded away from zero.

There is a smooth isometric identification of
\(\operatorname{Im}\mathbb H\) with \(H'\), given by
\begin{equation}\label{threeframe}
 d\longmapsto J_du_0+\langle d,R\rangle
                \left(n-\frac{J_Ru_0}{1+l}\right).
\end{equation}
For \(R\ne0\) it takes \(R/|R|\) to \(e\) and agrees with the
isometry of Lemma~\ref{spinident} on its orthogonal complement.
In this frame \(Y|_{H'}\) is a rotation with axial vector \(R\)
up to a choice of orientation. Let \(o\) be the unit normal to
the projected plane in this frame, chosen locally. It follows that
\[
              |[X,Y]|\asymp |L'|+|R\times o|.
\]
For \(R\ne0\), varying \(o\) supplies the last two independent
equations at a commuting frame. At \(R=0\), recall that \(R\)
varies in \(\eta^\perp\). If \(o\cdot\eta\ne0\), variation of \(R\)
supplies two independent equations.

It remains to consider \(R=0,\ o\cdot\eta=0\). Set
\(b'=o\cdot\eta\) and write
\[
 R=s'\frac{o-b'\eta}{\sqrt{1-(b')^2}}
       +t''\frac{\eta\times o}{\sqrt{1-(b')^2}} .
\]
These are smooth local coordinates for \(R\) together with the
plane parameters. In particular \(b'\) is one of the coordinates
for \(o\). The squared length of \(R\times o\) is
\((t'')^2+(s'b')^2\). We have \eqref{comparison} with
\(y_0=(L',t'')\), \(U=b'\), \(V'=s'\).
On the branch \(R=0\) use the \(\mathrm B\) representative. The
frame can be chosen smoothly along the branch near this point by
placing the projected plane and its marked vector as in the table.
The first component of \(\eta\) in that frame is \(b'\) up to
sign. The remaining two components have length near one, so
the parameters \(z,w\) also vary smoothly. The formula for \(c_{\mathrm B}\) is continuous there. In particular, at \(b'=0\) it agrees with the row
\(\mathrm S\) at speed zero. We have checked the continuity
required on the branch \(V'=0\). The division argument gives
\eqref{splitlittle}.

\subsection{When the two speeds agree}\label{equal}
At \(a=1\) the kernel of \(Y\) is spanned by \(n\), and the
restriction to \(n^\perp\) is \(J=J_R\). Near this point use
\(y=Yn\in n^\perp\) and the unit direction of \(R\) as parameters,
with \(a=(1-|y|^2)^{1/2}\) and \(J=J_{R/a}\).
The kernel vector \(e=a n+Jy\) varies smoothly. Identify
\(n^\perp\) with \(e^\perp\) by the shortest rotation carrying
\(n\) to \(e\). This rotation is smooth also at \(y=0\). In the
resulting coordinates the restriction of \(Y\) to the four-space
is
\begin{equation}\label{twospeeds}
 \frac{1+a}{2}J+\frac{1-a}{2}J_y,\qquad
 J_y=J\text{ on }\mathbb C y,\quad
 J_y=-J\text{ on }(\mathbb C y)^\perp ,
\end{equation}
where \(\mathbb C y=\operatorname{span}_{\mathbb R}(y,Jy)\) when
\(y\ne0\). Indeed the rotation takes \(Ju_0\) to
\(a Ju_0-l n=-m\) and fixes \(u_0\). Formula
\eqref{twospeeds} now follows from the fast and slow supports.
The second term is smooth at zero since \(1-a=|y|^2/(1+a)\).

The component of \(E\) in the kernel direction is given by two
graph coordinates \(L'\) over its projection to the four-space.
The equation \([X,Y]e=-YXe\) controls these two coordinates
uniformly, since \(a\) stays bounded away from zero. The
four-dimensional block of \(X\) is a positive multiple of an
oriented unit simple rotation \(X'\). We may choose the orientation
to agree with \(J\) at the central complex line.

Recall the elementary splitting of the rotations of an oriented
Euclidean four-space into the two commuting three-dimensional
ideals of self-dual and anti-self-dual two-forms. A unit simple
rotation has components of equal norm \(1/\sqrt2\) in the ideals.
Conversely any such pair gives a unit simple rotation, since its
exterior square is zero. Thus the two unit directions are independent
sphere coordinates for \(X'\). The two complex structures in
\eqref{twospeeds} lie in opposite ideals. In the ideal containing
\(J\), the bracket controls two coordinates \(r'\) measuring the
deviation of the first direction of \(X'\) from \(J/|J|\). In the
opposite ideal the direction of \(X'\) specifies a complex line
\(L\), the line obtained by setting \(r'=0\).
All these assertions also follow from
\[
             X'_L=\tfrac12(J+J_L),
\]
where \(J_L\) acts by \(J\) on \(L\) and \(-J\) on its complement.
In either ideal, the norm of the Lie bracket of two unit vectors is
a fixed positive multiple of the sine of the angle between them.

Write \(y=U+V'\) in the complex lines \(L,L^\perp\). For \(y\ne0\)
the cosine of the angle between \(J_L\) and \(J_y\) is
\(2|U|^2/|y|^2-1\). This follows by taking the trace of the product
of the two complex reflections \(2\pi_L-1\) and
\(2\pi_{\mathbb C y}-1\), where \(\pi\) denotes orthogonal projection.
The sine is \(2|U||V'|/|y|^2\). Since the two ideals are orthogonal,
we obtain the local estimate
\[
            |[X,Y]|\asymp |L'|+|r'|+|U|\,|V'|.
\]
Here \(U,V'\) are independent real two-vector coordinates after
choosing local unit frames in the two lines. Indeed, one first
chooses a local twistor representative \(q\), a unit direction
\(R/a\) in \(\eta^\perp\), the two unit directions specifying
\(X'\) in the transported four-space, and the two graph
coordinates. In particular \(n\) and \(J\) are now fixed. These
determine \(L\) in that four-space. One then specifies \(U,V'\)
and carries the resulting plane back by the rotation from \(n\)
to \(e\). This gives a smooth inverse chart. The remaining
parameters, including the marked vector on the plane, are free.
Since \(L'\) and \(r'\) each have two components, the rank of the
bracket differential at the intersection is four. In contrast,
the local model in Section~\ref{small} with \(s'=b'=0\) has
rank five.

Use the division argument with \(y_0=(L',r')\). The branch
\(V'=0,\ U\ne0\) is fast. By \eqref{ccoords} the corresponding
\(c_{\mathrm F}\) is identically zero, independently of the
direction of \(U\). The vector \(c_{\mathrm S}\) at \(a=1\)
also vanishes. Thus the continuity required by the division
argument holds at this intersection, proving \eqref{splitlittle}
at the last singular stratum.

\subsection{Completion of the first deformation}\label{completefirst}
We first verify directly that the aligned flags remain tangent to
totally geodesic flats for \(Q_\delta^{-1}\). Fix
\(P,p_0,q_0\) as in \eqref{aligned}. For any constants \(a',b'\)
put \(A_0=(1+t)a'+tb'\) and \(B_0=ta'+(4+t)b'\). On the curve
\[
  p(s)=\exp(sA_0P)p_0,\qquad
  q(s)=\exp(sB_0 C(P))q_0
\]
take \(x=a'Pp,\ v=4b'C(P)q\). These covectors have
\(X=a'P,\ Y=b'P\). The latter identity follows by rotating
\eqref{aligned}. In particular their right circle momentum is
zero. For the round product Hamiltonian the corresponding
motions have speeds \(a'\) and \(4b'\) in the two projected
angles, since \(P^2=-1\) on its support and
\(C(P)^2=-\operatorname{Id}/4\). The term \(t|Z|^2/2\)
adds the simultaneous infinitesimal rotation \(t(a'+b')P\),
by the cotangent action formula for a momentum. The polynomial
\(h\) and its full first differential vanish along the curve
because \(I=W=R=0\). Thus the displayed curve with its covectors
solves Hamilton's equations for \(Q_\delta/2\). Zero circle
momentum ensures its projection is a geodesic.

The map \((a',b')\mapsto(A_0,B_0)\) has determinant \(4+5t>0\).
Starting at any pair of marks on these circles proves that all
straight lines in the angular parameters are geodesics with
affine parameter. Polarization gives a zero second fundamental
form and zero intrinsic Christoffel symbols in these coordinates.
This proves the assertion independently of the later deformation.

We next exclude nonpositive planes with a limiting flag outside
\(\mathcal C\). If \(\delta\to0\) and the numerators are nonpositive,
compactness and \eqref{oneillformula} give, after passage to a
subsequence, a commuting split limit. Write \(d'\) for the actual
tilts and \(\mathcal B_0=[X,Y]\) for the split bracket. At zero
parameter the numerator is bounded below by
\[
                 c'(|d'|^2+|\mathcal B_0|^2)
\]
for a fixed \(c'>0\) near the limit. Indeed, the product controls
the tilts and the full bracket differs from the split bracket by
\(O(|d'|)\). The coefficient of \(\delta\) is
\(O(|d'|+|\mathcal B_0|)\), by \eqref{splitlittle}, smoothness
in the tilts, and the square in \eqref{oneillformula}. The remaining
terms are \(O(\delta^2)\). Hence \(|d'|+|\mathcal B_0|=O(\delta)\).
Take limits of the rescaled variables. Equations \eqref{scaled}
and \eqref{uniform} give a strictly positive limit unless the
limiting flag belongs to \(\mathcal C\).

Near \(\mathcal C\) the fast zero family of \(Q_0^{-1}\) is smooth.
The eight tilt directions and six bracket directions are independent
by Section~\ref{small}. They give a positive definite normal Hessian
by the preceding product and bracket bound. Use a smooth tubular
neighborhood and minimize on normal disks. We recall the argument
to make the uniformity of this step explicit. On sufficiently small
disks the fiberwise Hessian is positive definite, uniformly over
a compact part of the fast family containing \(\mathcal C\) in its
relative interior. The same holds for small parameters. The
implicit function theorem gives a unique interior local minimum
on each disk, depending smoothly on its center and the parameter.
We minimize the numerator in the local frames above, normalized at
the centers as in \eqref{split}. On overlaps, sign changes do not
alter the numerator. The leading nonzero coefficient for sectional
curvature is obtained by dividing by the initial squared area.

At a center on this family the minimum has zero constant and
linear coefficients. Its quadratic coefficient is the minimum
over all initial normal velocities of the quadratic Taylor
expression. In fact if the expansion is
\(N_0+\delta N_1+\delta^2 N_2+O(\delta^3)\), the expression is
\[
                N_2+dN_1(v_*)+\tfrac12 d^2N_0(v_*,v_*).
\]
In disk coordinates let \(A_0=d^2 N_0|_{\rm disk}\) and
\(l_0=dN_1|_{\rm disk}\). Differentiating the critical point
equation gives \(A_0 v_*=-l_0\). The value is
\(N_2-l_0^t A_0^{-1}l_0/2\). Since \(dN_0\) vanishes identically
along the fast family, its tangent space lies in the kernel of
\(d^2N_0\). Also \(N_1\) vanishes on that family by
\eqref{differential} and \eqref{oneillformula}, so \(dN_1\)
kills its tangent space. The quadratic expression is therefore
unchanged by adding any tangential velocity. In particular any
transverse complement gives the same answer. Using
\eqref{scaled} and \eqref{uniform} bounds this coefficient
from below by \(a^2/8\) for the numerator.

The two components of \(R\in\eta^\perp\) serve as coordinates
transverse to \(\mathcal C\) inside the fast family, since
\(y/|y|\) and \(R\) parametrize \(v\) near \(R=0\). Write the minimized numerator in these coordinates as
\(m(\delta,R,\zeta)\), where \(\zeta\) denotes the other
coordinates on the fast family. For every small \(\delta\), the
flat through an aligned flag makes the flag a critical zero by
Lemma~\ref{criticalflat}. Since the center is critical,
uniqueness on its normal disk makes it the minimizer at \(R=0\).
The chain rule gives
\[
   m(\delta,0,\zeta)=0,\qquad d_R m(\delta,0,\zeta)=0 .
\]
These identities hold even after taking three derivatives in
\(\delta\). Two integrations of the second derivatives in \(R\)
therefore give
\(\left|\partial_\delta^3 m(\delta,R,\zeta)\right|\le C |R|^2\)
uniformly on smaller charts covering \(\mathcal C\). Taylor's
theorem and \eqref{uniform} yield
\[
   m(\delta,R,\zeta)\ge
       \delta^2 |R|^2(1/8-C'|\delta|).
\]
The minima are strictly positive for \(R\ne0\) and small
\(\delta>0\). Their Hessian in \(R\) is positive at zero. Together with the positive
fiberwise Hessian this is precisely positivity of the full normal
Hessian, by a Schur complement. This proves
Proposition~\ref{firststage}. \hfill\(\square\)

\section{Moving flats and the two linear functions}\label{height}

Fix a sufficiently small positive \(\delta\) as in
Proposition~\ref{firststage}. We next add the term
\(r\langle TZ,Z\rangle\) of \eqref{finalmetric}. On the aligned
family the parameter \(r\) moves the supporting plane.

\begin{lemma}\label{moving}
Each aligned covector plane is dual for \(Q_{\delta,r}\) to the
tangent plane of a locally immersed totally geodesic flat. It has
affine parameters \(\sigma,\tau\) dual to the angular covectors in
\eqref{aligned}. Its common unit rotation satisfies
\begin{equation}\label{flow}
 \frac{dP}{d\ell}=[TP,P],\qquad \ell=r(\sigma+\tau).
\end{equation}
The relative angle of the marks \(p,n\) is
\(\theta+\sigma-4\tau\), with \(\theta\) the initial relative
angle. For all sufficiently small \(r\), the zero flags of
\(Q_{\delta,r}^{-1}\) remain precisely \(\mathcal C\), with
positive normal Hessian.
\end{lemma}

\begin{proof}
Solve \(U'=(TP)U\), \(U(0)=\operatorname{Id}\),
\(P=UP_0U^{-1}\), and denote the spin lift by \(\widehat U\).
Use the following parametrization before taking the right circle
quotient.
\begin{equation}\label{liftedflat}
 \begin{split}
 p&=U(\ell)\exp(((1+t)\sigma+t\tau)P_0)p_0,\\
 q&=\widehat U(\ell)\exp((t\sigma+(4+t)\tau)C(P_0))q_0 .
 \end{split}
\end{equation}
Here \(p_0,n_0\in\operatorname{im}P_0\). The formula for \(n\)
is obtained from the second line by equivariance. In particular
\(p,n\in\operatorname{im}P\) and their angular difference has the
stated value.

For a straight line in the parameter plane with constant velocity
\((a',b')\) use the covectors
\[
             x=a'Pp,\qquad v=4b'C(P)q .
\]
They have moments \(a'P,b'P\), and \(I,W,R\) vanish on their
linear span. Hence \(\delta h\) and its differential vanish along
this lift. The kinetic energy of the
round product gives the round great-circle motions with speeds
\(a'\) and \(4b'\) in the two projected angular variables.
The Hamiltonian \(\langle(t\operatorname{Id}+rT)Z,Z\rangle/2\)
generates at each phase point the cotangent action of
\((t\operatorname{Id}+rT)Z\). This follows by differentiating
the quadratic function of the linear momenta. Its commutator with
either moment is exactly the derivative prescribed by
\eqref{flow}, since \(Z=(a'+b')P\). Thus \eqref{liftedflat}
and the covectors above solve the full Hamilton equations.
The right circle momentum is zero, so these geodesics project.
The two coordinate fields are the duals of the angular covectors,
and their Gram matrix is
\[
 \begin{pmatrix}1+t&t\\t&4+t\end{pmatrix}
  +r\langle TP,P\rangle\begin{pmatrix}1&1\\1&1\end{pmatrix}.
\]
It is constant since \(T\) is self-adjoint and
\(\langle TP,[TP,P]\rangle=0\). All affine
lines are geodesics, which proves the assertion about the flat.

Its tangent plane is a critical zero by Lemma~\ref{criticalflat}.
At \(r=0\) the normal Hessian is
positive by Proposition~\ref{firststage}. Compactness and
continuity preserve strict convexity on small normal disks for
small \(r\), so their centers are still their unique minima.
The compact complement retains strictly positive curvature.
\end{proof}

\subsection{Which data enter the minimum?}
Along a totally geodesic flat, call the metric duals of the
parallel coordinate fields the angular covectors. We use the
following observation of Li and Petersen \cite[Lemma~5.3]{LP}.
For a cometric variation \(Q+uH+u^2H_2\), assume \(H\) vanishes
on angular pairs along the flat. The quadratic curvature coefficient
for any fixed initial variation of the point and plane is determined
by the following data along the flat.
\begin{enumerate}
\item The values of \(H\) with one angular covector and one arbitrary
covector.
\item The first derivatives of \(H\) on angular pairs in all ambient
directions.
\item The values of \(H_2\) on angular pairs.
\end{enumerate}
Indeed, writing \(g=Q^{-1}\), the metric coefficients of the
variation are \(-gHg\) and \(gHgHg-gH_2g\). Vary a flat patch
to realize the velocity of the point and the normal components of
the two frame velocities. The displayed metric coefficients show
that the induced metric through order two is fixed by the three
data and the chosen variation of the patch. In the Gauss equation,
the second fundamental form is initially zero. To see exactly what its first variation
uses, set \(k=-gHg\) and let \(E,F\) be parallel coordinate fields
on the patch, \(N\) a normal field and \(V_0\) the variation
field of the patch. The terms linear in \(k\) from moving the
restriction to the patch are
\[
  (\nabla_{V_0}k)(E,F)+k(\nabla_E V_0,F)+k(E,\nabla_F V_0).
\]
The term from differentiating the connection in the normal
component of the second fundamental form is
\[
 2g((\dot\nabla)_E F,N)
   =(\nabla_E k)(F,N)+(\nabla_F k)(E,N)-(\nabla_N k)(E,F).
\]
These formulas use only items 1 and 2, where first derivatives
are taken covariantly for the original metric. For the intrinsic
curvature, two more derivatives along the patch suffice. The
remaining terms use the initial metric and the chosen patch
variation. Every initial flag velocity is realized this way.
One can prescribe \(V_0\) and the two normal components of
\(\nabla_E V_0,\nabla_F V_0\) at one point independently, for
example in local coordinates using the value and linear terms of
a vector field on the patch. Initial accelerations of the moving
flag do not affect the quadratic coefficient, since the original
flag is critical. Passing between
covector and tangent velocities gives a translation determined by
the first item. This proves the observation.

\begin{lemma}\label{heights}
At \(r=0\), let \(Q_\delta+uH+u^2H_2\) be the variation in
\eqref{heightmetric}. On the normal disk centered at any
flag in \(\mathcal C\) with rotation \(P\), the first coefficient of
the minimum curvature numerator is zero. Its quadratic coefficient
\(B_\delta\) satisfies, for all sufficiently small fixed
\(\delta>0\),
\begin{equation}\label{heightlower}
 B_\delta\ \ge\ \tfrac1{10}
               \big(\langle A,P\rangle^2+\langle B,P\rangle^2\big).
\end{equation}
\end{lemma}

\begin{proof}
On the flat with \(r=0\) the rotation \(P\) is constant. Since
\(I_\eta,W_\eta\) vanish on both angular covectors, \(H\) vanishes
on angular pairs, giving zero first variation. Put
\(a'=\langle A,P\rangle,\ b'=\langle B,P\rangle\).
Replace \(A,B\) in the two perturbations by the constant
rotations \(a'P,b'P\), keeping this \(P\) fixed also when
varying the ambient point.
The difference in either product in \(H\) now has both factors
zero on angular covectors. It vanishes with one angular argument
and its first derivatives vanish on angular pairs. The difference
in \(H_2\) vanishes on angular pairs. By the preceding observation
the quadratic minimum is unchanged.

Let \(k=J_\eta Pn\). This is a unit vector orthogonal to the common
support, constant along the flat in \eqref{liftedflat} at \(r=0\).
Indeed the twistor data follow the rotation in the common support.
Let \(V_3=\operatorname{im}P+\mathbb R k\).
The rotations of \(V_3^\perp\) fix the marked point and the
angular covectors and preserve the substituted tensors. The fixed
component through the point is \(S(V_3)\times S(V_3)\). To see
this, a fixed twistor point has \(n\in V_3\) and \(J_\eta\)
preserves both \(V_3\cap n^\perp\) and \(V_3^\perp\). Indeed commutation with all rotations of
\(V_3^\perp\) forces the off-diagonal blocks of the complex
structure to vanish. The two restrictions are rotations by
\(\pm\pi/2\), with the choices of signs linked by the orientation
in Lemma~\ref{spinident}. On the connected component through the
flag their signs are fixed, using the induced orientation on
\(V_3\cap n^\perp\). Conversely, these choices give a unique fixed
twistor point for each \(n\in S(V_3)\). The fixed component is
totally geodesic for every metric in the substituted variation,
because any geodesic starting in its tangent space is fixed by
uniqueness. At a fixed point the metric pairs the fixed tangent
space orthogonally with its invariant complement. The induced
cometric can therefore be computed simply by restricting to fixed
covectors.

We justify why restricting to this component gives the
\emph{ambient} minimum. Denote the angular covector plane by
\(\Pi\). Use a circle-invariant connection to split flag velocities
into point velocities and elements of
\(\operatorname{Hom}(\Pi,\Pi^\perp)\). The latter identification
is the usual graph chart on the Grassmannian. Since the circle
fixes \(\Pi\) pointwise, a linear map in this space is invariant
exactly when its image lies in the fixed subspace of
\(\Pi^\perp\). Fixed point velocities are precisely the tangent
vectors of the fixed component. Thus the fixed flag velocities
are exactly the velocities obtained within its flag bundle.

Choose an auxiliary inner product invariant under this circle
by averaging. The Hessian of the unperturbed numerator has
kernel \(T\mathcal C\) and is positive definite on its orthogonal
complement for fixed \(\delta>0\). The derivative of the first
coefficient annihilates \(T\mathcal C\), since that coefficient
vanishes on the entire aligned family, also for the substituted
tensors. The minimizing velocity is therefore unique on the
orthogonal complement and independent, modulo \(T\mathcal C\),
of which complement is chosen. Its circle translates have the
same value, so uniqueness makes it fixed. By the preceding
description it can be realized in the fixed component. Conversely,
every velocity there is an admissible ambient velocity. Total
geodesy for the substituted metrics equates the two curvature
numerators. This proves equality of the minima.

For covectors represented by \(x\perp p,\ y\perp n\) in \(V_3\),
the restriction of \(Q_\delta\) to the fixed component is
\begin{equation}\label{fixedmetric}
 |x|^2+4|y|^2+60|X+Y|^2+\delta(18\rho-5)I_\eta W_\eta ,
\end{equation}
where \(X=p\wedge x,\ Y=n\wedge y\). Indeed, the twistor projection
restricts to a diffeomorphism of the second fixed sphere onto
\(S(V_3)\). The pullback of \(y\) by this projection is invariant,
so it is the unique invariant extension of this covector.
Proposition~\ref{submersionprop} gives \(v=4C(n\wedge y)q\)
and \(R=0\). For \(d\perp\eta\), \(J_d\) sends
\(V_3\cap n^\perp\) into \(V_3^\perp\). Indeed, for a unit vector
\(w\) in the former plane, \(J_dw\) is orthogonal to both \(w\)
and \(J_\eta w\) by Lemma~\ref{spinident}. Hence \(I,W\) are
parallel to \(\eta\), and \eqref{h} reduces to the last term
of \eqref{fixedmetric} after multiplication by \(\delta\).

At \(\delta=0\) the restricted normal Hessian is positive.
This follows directly from \eqref{fixedmetric} by \eqref{oneillformula}
for the diagonal \(\operatorname{SO}(3)\) action on the two spheres.
The two tilt directions are controlled by the product.
The moments of the two split covectors are unit axes under the
identification \(\mathfrak{so}(3)\cong\mathbb R^3\). Either axis
can vary freely on its unit sphere by rotating the corresponding
marked frame. At a common axis \(P\), the differential of the
bracket in these variables is
\((\dot X-\dot Y)\times P\), which has rank two. Hence the
kernel of the restricted Hessian is precisely the tangent space
of the aligned family in the fixed component. The ambient
direction corresponding to the twistor fiber does not occur in
this fixed space. Consequently this
restricted minimum depends smoothly on \(\delta\) down to zero.
Reducing to the fixed component before taking this limit avoids
inverting the degenerating ambient Hessian. We now compute this
restricted minimum at \(\delta=0\).

\paragraph{The four-dimensional calculation.}
Identify the rotations of \(V_3\) with vectors by the cross product,
using the orientation with \(J_\eta v'=n\times v'\) for
\(v'\in V_3\cap n^\perp\). Then \(I_\eta=n\cdot X\),
\(W_\eta=-p\cdot Y\), and \(P\) is the third unit vector. Use
angular coordinates \(\alpha_1,\alpha_2\) and heights \(s_0,h_0\)
with \(\omega(\varphi)=(\cos\varphi,\sin\varphi,0)\), so
\[
 p=\sqrt{1-s_0^2}\,\omega(\theta+\alpha_1)+s_0P,\qquad
 n=\sqrt{1-h_0^2}\,\omega(\alpha_2)+h_0P .
\]
Here the notation \(P\) in a vector expression uses the cross
product identification. Set \(c=\cos(\theta+\alpha_1-\alpha_2)\),
\(d=\sin(\theta+\alpha_1-\alpha_2)\).
In the curvature calculation write \((s_0,h_0)=u(s,h')\).
All blocks below still refer to the unscaled coordinate covectors.
Through the necessary orders the cometric blocks, in angular and
height coordinates, are
\[
 \begin{pmatrix}M+u^2 K&uB_*\\u B_*^t&D_*\end{pmatrix},
 \qquad
 M=\begin{pmatrix}61&60\\60&64\end{pmatrix},\qquad
 D_*=\begin{pmatrix}61&60c\\60c&64\end{pmatrix},
\]
\begin{equation}\label{heightblocks}
\begin{split}
 K_{11}&=61s^2,\quad K_{22}=64(h')^2,\\
 K_{12}&=60csh'+\tfrac12\big(a'(h'-cs)-b'(s-ch')\big)
                                       +\tfrac38 ca'b',\\
 B_*&=\begin{pmatrix}0&d(60s+b'/2)\\d(-60h'+a'/2)&0\end{pmatrix}.
\end{split}
\end{equation}
For example, the momenta of \(d\alpha_1,ds_0\) are
\(P-s_0\omega/\sqrt{1-s_0^2}\) and
\(-\sqrt{1-s_0^2}\,\omega'\). Substituting these and their analogues
for \(n\) gives \eqref{heightblocks}. A normal covector component
or normal velocity is of first order, so only degrees two, one and
zero, respectively, in the angular, mixed and normal blocks are
needed in \eqref{gradient}.

We choose a single transverse slice valid even when \(p=\pm n\).
At the flag under consideration keep both angles fixed and set the
second height to zero. Allow the first height to be \(u m_0\).
The covectors are
\[
  d\alpha_1+u(j_1\,ds_0+j_2\,dh_0),\qquad
  d\alpha_2+u j_3\,ds_0 ,
\]
in the original height coordinates. We claim that
\((j_1,j_2,j_3,m_0)\) give four independent transverse velocities.
Indeed, a velocity tangent to the aligned family keeps the plane
split, forcing \(j_2=j_3=0\). The second point and its angular
covector are now stationary, so the common support is stationary.
With the first angle fixed, the first point and the direction of
its angular covector must then also be stationary. Hence
\(m_0=j_1=0\). The flag bundle in dimension four has dimension
eight and its aligned family has dimension four, with two parameters
for the support and two for the marked points. This proves the claim.

Write \(x_1=(j_1,j_2)^t,\ x_2=(j_3,0)^t\), and let \(B_i\)
be the transpose of row \(i\) of \(B_*\). With \(\nabla\) acting
on \(s,h'\), put
\[
 \begin{split}
 z_i&=B_i+D_*x_i,\qquad
 \mathcal D_i=\sum_j M_{ij}\partial_{\alpha_j}+z_i\cdot\nabla,\\
 H_{ij}&=K_{ij}+B_i\cdot x_j+B_j\cdot x_i+x_i\cdot D_*x_j,\qquad
 j_*=\mathcal D_1 z_2-\mathcal D_2 z_1 .
 \end{split}
\]
For clarity, we first take derivatives with the rescaled heights
free. The Gram entries of the varied covectors are
\(M_{ij}+u^2H_{ij}+O(u^3)\). Their metric duals have angular
components \(M_{ij}+O(u^2)\) and height components \(uz_i+O(u^2)\)
in the original coordinates. A height derivative on a rescaled
function contributes a factor \(1/u\). The leading operators on
these functions are therefore \(\mathcal D_i\). The commutator
has height component \(u j_*+O(u^2)\) and angular component
\(O(u^2)\). The lower right block of the metric at \(u=0\) is
\(D_*^{-1}\). The coefficient of \(u^2\) from \eqref{gradient},
evaluated at \(\alpha_1=\alpha_2=0,\ s=m_0,\ h'=0\), is thus
\begin{align}
 &\tfrac12\big(\mathcal D_1^2H_{22}+\mathcal D_2^2H_{11}
             -(\mathcal D_1\mathcal D_2+\mathcal D_2\mathcal D_1)H_{12}\big)
  \notag\\
 &\quad+\tfrac14\big(\nabla H_{12}\cdot D_*\nabla H_{12}
       -\nabla H_{11}\cdot D_*\nabla H_{22}
       -3j_*\cdot D_*^{-1}j_*\big).\label{heightcalc}
\end{align}
Here is the minimization explicitly. Put
\[
 \Delta=21691-3600c^2,\qquad
 D=\det D_*=3904-3600c^2,\qquad
 b_0=(a',b')^t,\quad v_0=(j_1,j_2,j_3,m_0)^t .
\]
Multiply \eqref{heightcalc} by \(D\) and write the resulting
quadratic polynomial as
\[
   b_0^t L b_0+2b_0^t U v_0+v_0^t V v_0 .
\]
Equivalently its symmetric matrix is half its Hessian in
\((b_0,v_0)\). The matrix \(V\) is positive definite by the
transversality just proved and the positive normal Hessian for
\eqref{fixedmetric}. Direct expansion gives
\[
 \det V=3057647616000000\,\Delta(244-225c^2)^3 .
\]
In particular this determinant is nonzero on the closed interval
\(-1\le c\le1\). The matrix
\[
 W_0=\frac1{80\Delta}
 \begin{pmatrix}
  d(27000c^2-392182)&-63165dc\\
  -27000dc&-44775d\\
  -392400d&-108000dc\\
  c(26542-27000c^2)&44377-44835c^2
 \end{pmatrix}
\]
satisfies \(VW_0+U^t=0\). Completing the square gives the
minimizer \(v_0=W_0 b_0\) and a nonnegative remainder
\((v_0-W_0 b_0)^t V(v_0-W_0 b_0)/D\) in \eqref{heightcalc}.
The matrix of the minimum, \((L+UW_0)/D\), is
\begin{equation}\label{heightmatrix}
 \frac{1}{32(21691-3600c^2)}
 \begin{pmatrix}
  212768+14400c^2 &14400c^3-4324c\\
  14400c^3-4324c &115022+3600c^2
 \end{pmatrix}.
\end{equation}
To check the two matrix products one uses
\(\partial_{\alpha_1}=c\partial_d-d\partial_c
=-\partial_{\alpha_2}\) on functions of the relative angle,
followed by \(d^2=1-c^2\). For instance, setting all four
transverse velocities to zero gives
\[
 L=\begin{pmatrix}
 3721-3600c^2&450c^3-443c\\
 450c^3-443c&964-900c^2
 \end{pmatrix}.
\]
The function \texttt{getheight} checks \(VW_0+U^t=0\) and
\eqref{heightmatrix} by multiplication, and also checks the latter
by bordered minors. These are polynomial identities after the
positive denominators are cleared.

The absolute off-diagonal numerator in \eqref{heightmatrix} is at
most \(18724\). Both
eigenvalues are at least
\((115022-18724)/(32\cdot21691)>1/8\).
Smoothness on the compact restricted family gives the lower bound
\(1/10\) for small positive \(\delta\), uniformly for
\((a')^2+(b')^2=1\). Homogeneity and the fixed component argument
prove \eqref{heightlower}.
\end{proof}

\section{Motion of the supporting plane}\label{motion}
For a polynomial \(f\) on the rotation algebra let
\[
  \mathcal L f(P)=df_P([TP,P]),\qquad
  \Phi(P)=\tfrac12\mathcal L^2\Psi(P),\qquad
  s(P)=\sqrt{\langle A,P\rangle^2+\langle B,P\rangle^2}.
\]
Thus \(\Phi\) is a homogeneous quartic and is half the second
derivative of \(\Psi\) along \eqref{flow}. By \eqref{heightlower}
we need positivity of \(\Phi\) where \(s(P)=0\). The following
estimate also controls the region close to that set.

\begin{lemma}\label{escape}
For \(A,B,T,\Psi\) in \eqref{TAB} and \eqref{Pmetric}, every
unit simple rotation \(P\) satisfies
\begin{equation}\label{escapeineq}
                   \Phi(P)\ \ge\ \frac{1}{200}-1600s(P).
\end{equation}
\end{lemma}

\begin{proof}
We first compute the quartic, then give a Gram matrix for its
restriction, and finally bound the error away from that restriction.

For clarity, let \(V_1=[TP,P]\) and
\(V_2=[TV_1,P]+[TP,V_1]\). If \(\Psi(U,V')\) denotes the
symmetric polarization of \(\Psi\), then
\begin{equation}\label{phiexplicit}
              \Phi(P)=\Psi(V_1)+\Psi(P,V_2).
\end{equation}
Indeed, \(V_1,V_2\) are the first two derivatives of \(P\)
along \eqref{flow}. All derivatives are taken in the full
ten-dimensional rotation algebra before restricting the variables.

\paragraph{Eliminating the two linear forms.}
In this proof only, write \(z=(a,b,c,d,e,f,g,h)\in\mathbb R^8\)
for the last eight entries of \(P\) in lexicographic order, and put
\[
      P_0(z)=(-f,d,a,b,c,d,e,f,g,h).
\]
Thus \(s(P)=|P-P_0(z)|\). On the linear space \(s=0\),
three of the five Pl\"ucker polynomials
\(P_{ij}P_{kl}-P_{ik}P_{jl}+P_{il}P_{jk}\), \(i<j<k<l\),
are
\[
     q_1=ac-d^2-f^2,\quad q_2=-ag+bf+dh,\quad q_3=ch-dg+ef .
\]
They correspond to \(0123,0234,1234\), respectively.
The Pl\"ucker polynomials vanish on a simple rotation since they
are the coordinates of half its exterior square. Set
\[
\begin{aligned}
 R_1={}&-10a^2-15ac-2ah-13c^2-3ch-15e^2-4f^2-6g^2-6h^2,\\
 R_2={}&4b(e+f),\qquad R_3=2b^2-4c^2-6e^2+4g^2,\\
 F(z)={}&\Phi(P_0(z))+R_1q_1+R_2q_2+R_3q_3 .
\end{aligned}
\]
The three multiples change the polynomial off the locus of
simple rotations. They give a positive definite Gram matrix for
a quartic in eight unrestricted variables. More precisely,
\begin{equation}\label{quarticbound}
                    F(z)\ \ge\ \tfrac1{50}|z|^4.
\end{equation}

\paragraph{The Gram matrix.}
Let \(m\) be the column of all \(36\) quadratic monomials
\(z^\alpha\), ordered by the pairs \(ij\) of indices in
\(z_i z_j\), \(1\le i\le j\le8\), in lexicographic order.
For \(|\alpha|=2\) put \(w_\alpha=\binom{2}{\alpha}\)
and \(D=\operatorname{diag}(w_\alpha)\), so \(m^t Dm=|z|^4\).
Write
\[
           F(z)-2|z|^4=\sum_{|\nu|=4}k_\nu z^\nu .
\]
Use the following symmetric matrix, whose entries require only
quartic coefficients,
\begin{equation}\label{gram36}
       G_{\alpha\beta}=2D_{\alpha\beta}
          +\frac{w_\alpha w_\beta}{\binom{4}{\alpha+\beta}}
                         k_{\alpha+\beta}.
\end{equation}
The multinomial theorem gives
\(\sum_{\alpha+\beta=\nu}w_\alpha w_\beta=\binom4\nu\).
Consequently \(m^tGm=F\). Subtract \(D/50\) from \(G\)
and use symmetric elimination without permutations. The
following table gives the integer parts of \(1000\) times the
successive pivots.
\begin{center}
\small
\begin{tabular}{@{}rrrrrrr@{}}
\toprule
Indices&\multicolumn{6}{c}{Scaled pivots, rounded down}\\
\midrule
 \(1\)--\(6\)&3980&2626&7548&2626&2960&5875\\
 \(7\)--\(12\)&2864&3020&1948&1584&1257&1920\\
 \(13\)--\(18\)&636&2228&1785&918&508&3756\\
 \(19\)--\(24\)&3092&2695&3318&2446&5214&2189\\
 \(25\)--\(30\)&3163&655&1493&1223&5099&3280\\
 \(31\)--\(36\)&821&1592&1336&509&28&365\\
\bottomrule
\end{tabular}
\end{center}
For reproducibility, form the skew matrices with lower triangular
entry \(P_{ij}\) at position \((j,i)\), and use
\eqref{phiexplicit} or apply the operator
\(\sum_{i<j}[TP,P]_{ij}\partial_{P_{ij}}\) twice to
\(\Psi\) and divide by two. Substitute \(P_0(z)\), add the
three multiples above and form \eqref{gram36}. Starting with
\(M=G-D/50\), at step \(k\) record \(M_{kk}\) and replace
\[
         M_{ij}\longleftarrow M_{ij}
                    -M_{ik}M_{kj}/M_{kk}\qquad (i,j>k).
\]
These instructions use rational arithmetic throughout. For
example the smallest pivot, the thirty-fifth, is
\(982470310040395181/33938621561697311100\).
The routine \texttt{motion} checks the polynomial identity and
all the indicated floors. Since each pivot is positive, completing
the squares proves \eqref{quarticbound}.

\paragraph{Returning to a unit simple rotation.}
Set \(s=s(P)\). Both \(P\) and \(P_0(z)\) lie in the unit
coordinate cube \([-1,1]^{10}\), and only the first two entries
can differ. If \(\Phi(P)=\sum_\nu t_\nu P^\nu\), expansion
of \eqref{phiexplicit} gives
\[
       \sum_\nu(\nu_{01}+\nu_{02})|t_\nu|=1502 .
\]
This is also checked in \texttt{motion}. Telescoping the four
factors of each monomial therefore gives
\(\big|\Phi(P)-\Phi(P_0(z))\big|\le1502s\).
The three Pl\"ucker polynomials at \(P\) vanish. Subtracting
their values from their restrictions at \(P_0(z)\) gives
\[
     q_1=-(P_{01}+f)f+(P_{02}-d)d,\quad
     q_2=-(P_{02}-d)h,\quad q_3=0.
\]
Thus \(|q_1|,|q_2|\le s\), since \(|z|\le1\).
We also have \(|R_1|\le74,\ |R_2|\le8\). It follows that
\[
                  \Phi(P)\ge |z|^4/50-1584s .
\]
Finally \(1\le s+|P_0(z)|\le s+\sqrt2\,|z|\), so
\(4|z|^4\ge\max(1-s,0)^4\ge1-4s\).
This gives \eqref{escapeineq}.
\end{proof}

\section{Strict positivity}\label{finish}

\begin{proof}[Proof of Theorem~\ref{main}]
Fix \(\delta>0\) for which Proposition~\ref{firststage} and
Lemma~\ref{heights} hold. For the moment regard \(u\) as independent of
\(r,\lambda\) in
\eqref{finalmetric}. By Lemma~\ref{moving}, at \(u=0\) the
centers of the normal disks to \(\mathcal C\) are the unique
minima on their disks, for small \(r\). Use local smooth frames
equal to the angular covectors at the centers. The minimum
numerator on each disk is smooth in all small parameters.
Its first derivative in \(u\) is the derivative at the center.
Use affine coordinates \(\sigma,\tau\) on the moving flat. For a
change \(h'\) of the inverse metric its contribution to that
derivative is
\begin{equation}\label{firstmoving}
       \tfrac12\big(\partial_\sigma^2 h'_{22}
                 +\partial_\tau^2 h'_{11}
                 -2\partial_\sigma\partial_\tau h'_{12}\big),
\end{equation}
as in \eqref{variation}. The entries are evaluated on the angular
covectors along \eqref{liftedflat}.

The term \(H\) vanishes on angular pairs along the whole flat.
For the angular covectors \(\alpha_1,\alpha_2\) one has
\(Y_{\alpha_1}=0\) and \(Y_{\alpha_2}=P(\ell)\).
Consequently the restriction of \(-\Psi(X,Y)\) to an angular
combination \(a'\alpha_1+b'\alpha_2\) is
\(-a'b'\Psi(P(\ell))\). Its \(11\) and \(22\) entries are
zero and its \(12\) entry is \(-\Psi(P(\ell))/2\).
Since \(\ell=r(\sigma+\tau)\), its contribution in
\eqref{firstmoving} is precisely
\[
         \tfrac12\partial_\sigma\partial_\tau
           \Psi(P(\ell))\big|_{\sigma=\tau=0}
             =r^2\Phi(P).
\]
This holds at every relative angle, including both parallel
configurations. The linear coefficient in \(u\) is therefore
\(\lambda\varepsilon r^2\Phi(P)\).

The two estimates \eqref{heightlower} and \eqref{escapeineq}
now combine directly. At each center let \(s=s(P)\). Since
\(\varepsilon=10^{-10}\), completing the square gives
\begin{align}
 B_\delta+\varepsilon\Phi(P)
  &\ge\frac{s^2}{10}+\varepsilon\big(\tfrac1{200}-1600s\big)
       \notag\\
  &=\frac{(s-8000\varepsilon)^2}{10}
       +\varepsilon\big(\tfrac1{200}-6400000\varepsilon\big)
    \ \ge\ \frac{\varepsilon}{250}.\label{jointbound}
\end{align}

We spell out the uniform remainder since the three small
parameters play different roles. Denote the minimum of the
numerator on the disk centered at a flag \(z\) by \(m_z(r,\lambda,u)\).
At \(u=0\) this minimum is identically zero for all small
\(r,\lambda\). At \(r=\lambda=0\) the quadratic coefficient in
\(u\) is precisely \(B_\delta(z)\). Taylor's formula in \(u\)
therefore gives
\[
 m_z(r,\lambda,u)=u\lambda\varepsilon r^2\Phi(P)
        +u^2 B_\delta(z)+O_\delta\big(u^2(|r|+|\lambda|)+|u|^3\big).
\]
Indeed, the second coefficient is smooth in \(r,\lambda\) with
bounded first derivatives. The third derivative in \(u\) is bounded
on a compact neighborhood in each of finitely many local charts.
The first coefficient was calculated exactly for every small \(r\).
There is therefore no error of order \(u\) to absorb. Now imposing
\(u=\lambda r^2\) gives uniformly
\[
     \min_{\rm disk} N_{g^{-1}}=
       \lambda^2r^4\big(B_\delta+\varepsilon\Phi(P)+O_\delta(r+\lambda)\big).
\]
The constants here may depend on the fixed \(\delta\). By
\eqref{jointbound} this is strictly positive for all sufficiently small \(r,\lambda>0\).
On the compact complement of the disks the curvature was bounded
away from zero for \(Q_\delta^{-1}\) and stays positive by
continuity. It remains to relate the order of the numerator to
\eqref{minimumorder}. At \(r=u=0\) the Gram determinant at the
centers is \(61\cdot64-60^2=304\). On the closed normal disks,
using finitely many local choices of frames, it stays uniformly bounded
above and below by positive constants, by continuity. The lower
bound in \eqref{minimumorder} follows. For the upper bound take the
minimizer of the numerator on any one disk. Its numerator is
\(O_\delta(\lambda^2r^4)\) by the same expansion, and its Gram
determinant stays bounded below. This proves \eqref{minimumorder}.
Proposition~\ref{submersionprop} supplies all three
submersions for the same choice of parameters and gives the
claimed limiting metrics. This completes the proof of
Theorem~\ref{main}.
\end{proof}

\begin{corollary}\label{nearbybase}
Fix \(\delta\) as in the proof of Theorem~\ref{main}, and use
fixed background metrics to measure \(C^2\) norms. There is
\(\kappa_\delta>0\) such that for all sufficiently small
\(r,\lambda>0\) the following assertions hold.
\begin{enumerate}[label=\textup{(\roman*)}]
\item Every pair of smooth metrics \(b,c\) with
\[
       \|b-b_r\|_{C^2}+\|c-c_r\|_{C^2}
                    <\kappa_\delta\lambda^2r^4
\]
is realized by a positively curved metric on the product for
which \(\pi_1,\pi_2\) are Riemannian submersions onto these bases.
\item The two four-sphere metrics can also be prescribed
independently. If
\[
        \|b-b_r\|_{C^2}+\|\bar b-\bar b_r\|_{C^2}
                      <\kappa_\delta\lambda^2r^4 ,
\]
there are a positively curved metric on the product and a metric
\(c\) on \(\mathbb{CP}^3\) making all three maps
\(\pi_1,\pi_2,\nu\) Riemannian submersions with respective
base metrics \(b,c,\bar b\).
\end{enumerate}
\end{corollary}
\begin{proof}
As in Li and Petersen \cite[Corollary~12.4]{LP}, change only
the diagonal blocks of the cometric. Set
\[
\begin{aligned}
    g_{b,c}^{-1}((x,v),(x,v))={}&g^{-1}((x,v),(x,v))\\
          &+(b^{-1}-b_r^{-1})(x,x)+(c^{-1}-c_r^{-1})(v,v).
\end{aligned}
\]
The initial family and its bases extend smoothly to
\(r=\lambda=0\) with positive definite limits. Consequently
the cometrics stay uniformly positive definite for sufficiently
small changes of \(b,c\). In finitely many coordinate charts,
matrix inversion and the formula for sectional curvature depend
smoothly on the metric and its derivatives through order two.
Evaluate on frames orthonormal for a fixed background metric.
Their Gram determinants are uniformly bounded away from zero.
Compactness and the mean value theorem give
\[
 \sup_{\Pi}|\sec_{g_{b,c}}(\Pi)-\sec_g(\Pi)|
 \le K_\delta\big(\|b-b_r\|_{C^2}+\|c-c_r\|_{C^2}\big)
\]
with \(K_\delta\) independent of \(r,\lambda\).
Taking \(K_\delta\kappa_\delta<c_\delta/2\) in
\eqref{minimumorder} proves positivity. The two restrictions
to pure covectors prove (i) by Proposition~\ref{submersionprop}.

For (ii), take the horizontal lift
\(j:\nu^*TS^4\to T\mathbb{CP}^3\) for a fixed smooth horizontal
distribution, for instance the Fubini--Study orthogonal complement
of \(\ker d\nu\). Then \(d\nu\circ j=\operatorname{Id}\).
Define
\[
 c^{-1}(v,v)=c_r^{-1}(v,v)
          +(\bar b^{-1}-\bar b_r^{-1})(j^*v,j^*v).
\]
On \(v=(d\nu)^*y'\) the right side is exactly
\(\bar b^{-1}(y',y')\). The new cometric remains positive
definite and \(\|c-c_r\|_{C^2}\le K'\|\bar b-\bar b_r\|_{C^2}\)
for a uniform constant \(K'\), since \(j\) is fixed and the
spaces are compact. Apply the construction in (i), decreasing
the common constant \(\kappa_\delta\) by a factor
\(\max(1,K')\) if necessary.
\end{proof}

The radii in Corollary~\ref{nearbybase} tend to zero as \(r\to0\).
The argument does not assert that an exactly round base is attained.

\begin{remark}\label{nonfat}
The projections have a geometric restriction. None of
\(\pi_1,\pi_2,\nu\circ\pi_2\) can have totally geodesic fibers
for a positively curved total metric making it a Riemannian
submersion. Indeed, write \(\mathcal H,\mathcal V\) for the
horizontal and vertical spaces and \(A_XY\) for the vertical
part of \(\nabla_XY\) on horizontal fields. For totally geodesic
fibers, O'Neill's mixed curvature formula \cite{ON} gives
\[
           \sec(X,U)=|A_X^*U|^2
\]
for unit horizontal \(X\) and unit vertical \(U\).
For either map onto a four-sphere, \(A_X^*\) takes the
six-dimensional vertical space into the three-dimensional
space \(\mathcal H\cap X^\perp\), so it has a nonzero kernel.
For \(\pi_2\) put \(\omega_U(X,Y)=\langle A_XY,U\rangle\).
This is a two-form since \(A_XY=-A_YX\). The coefficient of
\(\omega_U^3\) in a volume form on the six-dimensional
horizontal space is an odd continuous function of \(U\).
It vanishes somewhere on the connected unit sphere in
\(\mathcal V\). For that \(U\) the two-form is degenerate,
so some unit \(X\) has \(A_X^*U=0\). Both cases contradict
strict positivity if the fibers are totally geodesic.
\end{remark}

\subsection*{Verification of the calculations}

\paragraph{Exact verification.}
The standalone source \texttt{verify.py} uses Python, NumPy and
\texttt{python-flint}. Running \texttt{python verify.py} checks
the spin and twistor identities of Section~\ref{metric} with
all eight coordinates of \(q\) indeterminate. It also checks
\eqref{differential} with the printed table \eqref{ccoords}, the
three determinant pairs \eqref{bordered} and the four Bernstein
bounds, the minimizing velocities and matrix \eqref{heightmatrix},
and the quartic estimate in Lemma~\ref{escape}. The geometric
reductions, including the division argument of Section~\ref{sing},
are proved separately above.

\paragraph{Checks in quotient coordinates.}
The supplementary programs \texttt{check\_coordinates.py} and
\texttt{audit\_symbolic.py} use the covariant metric in coordinates
on the ten-dimensional quotient. They take
\(p(z)=(p_0+Ez)/\sqrt{1+|z|^2}\) and
\(q(w)=(q_0+Fw)/\sqrt{1+|w|^2}\), where the columns of \(E,F\)
are orthonormal tangent and horizontal frames at the centers.
For instance, on the second factor the horizontal lift of \(dw_i\)
in the round identification is
\[
  \sqrt{1+|w|^2}\big(F_i-w_iq_0
          -\langle F_i,(Fw)\eta\rangle q_0\eta\big).
\]
It annihilates \(q(w)\) and \(q(w)\eta\), and pairing it with
\(\partial_{w_j}q\) gives \(\delta_{ij}\). In these coordinates
one can invert the cometric through second order and compute the
curvature numerator using Christoffel symbols.

The first script tests rational examples. The second keeps both
circles and all eleven split velocities and eight tilts symbolic.
It compares the coordinate numerator with the Schur complement
in Section~\ref{cert} after substituting the actual differential
of the bracket for \(b\). This verifies the formula for
realizable velocities even at a rank drop. The enlarged estimate
for arbitrary \(b\) is checked separately by the determinant
calculation. The same coordinate method verifies the
fixed-component minimum for all angles in Section~\ref{height}.

\paragraph{Alternative arithmetic checks.}
The supplementary file \texttt{minimizers.json} stores for each
row an integer polynomial vector \(v\) of length \(26\) and a
polynomial \(N\). The script \texttt{check\_minima.py} checks
\(\mathcal M v=N e_{15}\), where \(e_{15}\) is the fifteenth
coordinate vector. It verifies \(v_{15}>0\) and
\(8N>v_{15}\) in the first two rows, and verifies
\(8(N/a^2)>v_{15}\) after exact division in the fast row.
In fact, dividing \(v\) by \(v_{15}\) solves the stationarity
equations in the fourteen variables and the eleven auxiliary
variables. The minimum is \(N/v_{15}\) by the same Schur
complement argument as in Section~\ref{cert}. This checks
the bound using multiplication in place of a determinant
calculation. The script \texttt{check\_motion.py} evaluates
\eqref{phiexplicit} on integral inputs and recovers all quartic
coefficients by fourth differences. Integer determinants then
give the same pivot table as \eqref{gram36}. Finally
\texttt{check\_full\_metric.py} checks both diagonal blocks and
the twistor pullback at nine rational examples. At the seven
aligned flags it also computes the linear coefficient in
\eqref{firstmoving} using Christoffel symbols. The uniform
estimates use the identities on the full parameter sets.

\section{The fibers and the smooth structure}\label{application}

\subsection{The two diffeomorphism types in maximal dimension}

\begin{proposition}\label{fiberrings}
Let \(\pi:S^4\times\mathbb{CP}^3\to B_0\) be a smooth surjective
submersion onto a connected four-manifold without boundary, with
connected fibers. Then \(B_0\) is homotopy equivalent to \(S^4\).
The fiber is diffeomorphic to \(\mathbb{CP}^3\) or to
\(S^4\times S^2\). Both possibilities occur for the
single positively curved metric of Theorem~\ref{main}.
\end{proposition}

\begin{proof}
Continue to write \(M_0=S^4\times\mathbb{CP}^3\). The homotopy
sequence of the fiber bundle gives \(\pi_1(B_0)=0\) since the
fiber \(F\) is connected. The pullback on rational cohomology
is injective. Indeed any nonzero class pairs with a complementary
class to give a nonzero multiple of the top class by Poincar\'e
duality, and \eqref{transfer} shows that the latter pulls back
nontrivially. Write
\[
  H^*(M_0;\mathbb Z)=\mathbb Z[x,y]/(x^4,y^2),
             \qquad |x|=2,\quad |y|=4 ,
\]
where \(x\) comes from \(\mathbb{CP}^3\) and \(y\) from \(S^4\).
Any nonzero rational multiple of \(x\) has nonzero cube.
Dimension therefore forces \(H^2(B_0;\mathbb Q)=0\).
The integral group \(H^2(B_0;\mathbb Z)\) is torsion-free by
simple connectivity and the universal coefficient theorem.
By duality \(B_0\) is an integral homology sphere. The Hurewicz
theorem gives a map \(S^4\to B_0\) of degree one, which is a
homotopy equivalence by the homological Whitehead theorem.

The homotopy sequence now gives \(\pi_1(F)=0\) and
\(\pi_2(F)\cong\pi_2(M_0)\cong\mathbb Z\). Hence
\(H_2(F;\mathbb Z)\cong\mathbb Z\). From
\(\chi(F)=8/2=4\) and Poincar\'e duality we get \(b_3(F)=0\).
There is no torsion in \(H^3(F;\mathbb Z)\), by the universal
coefficient theorem and freeness of \(H_2(F;\mathbb Z)\).
In particular the integral cohomology of \(F\) is concentrated
in even degrees and is free of rank one in degrees \(0,2,4,6\).

The integral cohomology Serre spectral sequence has only columns
\(0,4\) and only even rows. It collapses since a differential
raises total degree by one. The edge map given by restriction to
the fiber is therefore surjective, and in degree four we get
\[
  0\longrightarrow H^4(B_0;\mathbb Z)
    \xrightarrow{\ \pi^*\ } H^4(M_0;\mathbb Z)
    \longrightarrow H^4(F;\mathbb Z)\longrightarrow 0 .
\]
For a generator \(u\) of \(H^4(B_0;\mathbb Z)\), the element
\(\pi^*u=\alpha x^2+\beta y\) is primitive and has square
\(2\alpha\beta x^2y=0\). Thus it equals \(\pm y\) or
\(\pm x^2\). Restriction factors through the quotient ring by
this element. In either case the quotient and the cohomology
of \(F\) are free of the same rank in each degree, so the
surjection is an isomorphism. The quotients are respectively
\(\mathbb Z[x]/(x^4)\) and \(\mathbb Z[x,y]/(x^2,y^2)\).

It remains to determine the smooth type. Write \(i:F\to M_0\)
for the inclusion and \(\xi=i^*x\). The normal bundle of \(F\)
is the trivial bundle with fiber \(T_{\pi(F)}B_0\), via \(d\pi\).
Hence \(TF\oplus\mathbb R^4\cong i^*TM_0\). The tangent bundle
of \(S^4\) is stably trivial, and the Euler sequence on
\(\mathbb{CP}^3\) gives \(c_1=4x,\ c_2=6x^2\) on that factor.
Since \(w_2\) is the reduction of \(c_1\) modulo two and
\(p_1=c_1^2-2c_2\) for an underlying real bundle, we obtain
\[
                 w_2(TF)=0,\qquad p_1(TF)=4\xi^2.
\]
Wall's classification \cite[Theorem~5, p.~361]{Wall} applies
to closed simply connected spin six-manifolds with torsion-free
homology. The invariants are \(H^2,H^3\), the integral triple
cup product on \(H^2\), and the linear form given by pairing
\(p_1\) with \(H^2\). Here \(H^2=\mathbb Z\xi\) and \(H^3=0\).
In the first ring choose the orientation with
\(\langle\xi^3,[F]\rangle=1\). The cubic and Pontryagin numbers
on \(\xi\) are then \(1,4\), as for \(\mathbb{CP}^3\). In the
second ring both are zero, as for \(S^4\times S^2\), whose
tangent bundle is stably trivial. This proves the asserted
diffeomorphism types. Corollary~\ref{optimal} realizes both.
\end{proof}

\subsection{Stabilization by the projective factor}

Here a smooth homotopy four-sphere is a closed smooth manifold
homotopy equivalent to \(S^4\). The following consequence uses
no assumption about which smooth structures occur on \(S^4\).

\begin{corollary}\label{stabilize}
Let \(X\) be a smooth homotopy four-sphere, with any smooth structure.
The closed simply connected manifold \(X\times\mathbb{CP}^3\) admits a
smooth metric of strictly positive sectional curvature. It is
diffeomorphic to \(S^4\times\mathbb{CP}^3\) and is not homotopy equivalent
to any product of positive-dimensional spheres.
\end{corollary}

\begin{proof}
The intersection forms of \(X\) and \(S^4\) are both zero. Kreck's
theorem \cite[p.~2]{Kreck} gives a smooth \(h\)-cobordism \(W\) between
them. Taking the product with \(\mathbb{CP}^3\) preserves the homotopy
equivalences at both ends. The resulting cobordism is simply connected
of dimension eleven. The smooth \(h\)-cobordism theorem \cite{Milnor}
therefore gives the asserted diffeomorphism, along which we pull back
the metric of Theorem~\ref{main}.

By the integral K\"unneth formula,
\[
 H^*(X\times\mathbb{CP}^3;\mathbb Z)
   =\mathbb Z[u,v]/(u^4,v^2),\qquad |u|=2,\quad |v|=4.
\]
Thus \(H^2\) has rank one and its generator has nonzero square. A
simply connected product of spheres with \(H^2\) of rank one has
exactly one two-sphere factor. The corresponding generator has square
zero. The cohomology rings cannot be isomorphic.
\end{proof}

The same argument with any simply connected closed manifold \(N\)
of positive dimension gives \(X\times N\cong S^4\times N\)
smoothly. In particular it applies when \(N=S^4\). This use of
the smooth \(h\)-cobordism theorem takes place only after forming
the product. The original cobordism has dimension five.

\begin{remark}
The diffeomorphism in Corollary~\ref{stabilize} is not asserted
to preserve the projections. Pullback still gives the
submersions of Theorem~\ref{main} by precomposing \(\pi_1\)
and \(\pi_2\) with the diffeomorphism. If a metric of positive sectional curvature on
\(X\times\mathbb{CP}^3\) made the projection onto \(X\) a
Riemannian submersion, every two-plane in \(X\) would have a
horizontal lift of positive curvature. O'Neill's formula
\cite{ON} would imply \(\sec_X>0\). The stabilization argument
alone gives no such conclusion about \(X\).
\end{remark}

\subsection{Smooth structures on the total space}

There is a distinction between changing the smooth structure
of a factor and changing that of the ten-dimensional total space.
The following consequence uses the diffeomorphism classification
of Basu, Kasilingam and Sarkar \cite[Theorem~3.24]{BKS}.
This classification plays no role in Theorem~\ref{main} or
Corollary~\ref{stabilize}.

\begin{corollary}\label{smoothcase}
For a closed smooth manifold \(M\) homeomorphic to
\(S^4\times\mathbb{CP}^3\), the following conditions are equivalent.
\begin{enumerate}[label=\textup{(\roman*)}]
\item \(M\) is diffeomorphic to the standard smooth product.
\item \(M\) admits a metric of strictly positive sectional curvature.
\item \(M\) admits a metric of nonnegative sectional curvature.
\item \(M\) admits a metric of positive scalar curvature.
\item The real Dirac index \(\alpha(M)\in KO_{10}(\mathrm{pt})\)
vanishes.
\end{enumerate}
\end{corollary}
\begin{proof}
Write \(M_0=S^4\times\mathbb{CP}^3\). By
\cite[Theorem~3.24]{BKS}, the possibilities up to diffeomorphism
are \(M_0\) and \(M_0\#\Sigma\), where \(\Sigma\) represents the
element of order two in the group
\(\Theta_{10}\cong\mathbb Z/6\) of homotopy ten-spheres
\cite{KM}. Both are simply connected and spin. Indeed we
computed \(w_2(M_0)=0\) above, and the two summand spin structures
glue since the separating nine-sphere has a unique spin structure.
Simple connectivity gives uniqueness of the spin structure for
each orientation.

The index of \(M_0\) is zero since the ordinary product metric
has positive scalar curvature. By Crowley, Schick and Steimle
\cite[Theorem~1.1]{CSS}, with \(j=1\) and \(\epsilon=2\),
there is a homotopy ten-sphere of order two with nonzero real
Dirac index. There is only one such order-two class. The index
is additive in spin bordism, and attaching a one-handle between
the two components gives a spin bordism from their disjoint union
to their connected sum. Thus
\[
   \alpha(M_0\#\Sigma)=\alpha(M_0)+\alpha(\Sigma)
                     =1\quad\text{in }KO_{10}(\mathrm{pt})
                        \cong\mathbb Z/2.
\]
Consequently \textup{(v)} implies \textup{(i)}.

By Theorem~\ref{main}, \textup{(i)} implies \textup{(ii)}, which
implies both \textup{(iii)} and \textup{(iv)}. Either of the latter
conditions gives a metric with nonnegative scalar curvature
positive somewhere. In case \textup{(iii)}, identically zero
scalar curvature would force every sectional curvature to vanish,
and a complete simply connected flat ten-manifold is Euclidean.
For such a metric with scalar curvature positive somewhere, the
Schr\"odinger--Lichnerowicz identity
\(D^2=\nabla^*\nabla+\mathrm{scal}/4\) implies that any harmonic
spinor is parallel and vanishes where the scalar curvature is
positive. The kernel is therefore zero, which proves
\textup{(v)} by the real index obstruction \cite{Hitchin}.
\end{proof}

\bigskip
\noindent
\begin{minipage}{\linewidth}
\small
\begin{tabular*}{\linewidth}{@{\extracolsep{\fill}}lll@{}}
\textbf{Kefeng Liu} & Chongqing University of Technology &
  \href{mailto:kefengliu@cqut.edu.cn}{\texttt{kefengliu@cqut.edu.cn}} \\[4pt]
\textbf{Siyi Wang} & Zhejiang University &
  \href{mailto:siyiw@zju.edu.cn}{\texttt{siyiw@zju.edu.cn}} \\[4pt]
\textbf{Hao Xu} & Chongqing University of Technology &
  \href{mailto:haoxu@cqut.edu.cn}{\texttt{haoxu@cqut.edu.cn}}
\end{tabular*}
\end{minipage}
\end{document}